\documentclass[reqno,11pt]{amsart}
\usepackage{relsize}
\usepackage{scalerel}
\usepackage[margin=1in]{geometry}
\usepackage{stackengine,wasysym}
\usepackage{todonotes}
\usepackage{xcolor}
\usepackage{mathrsfs}
\usepackage{dsfont}
\usepackage{mathtools}
\usepackage[hyperfootnotes=false,colorlinks=true,linkcolor = blue, urlcolor  = blue, citecolor = blue]{hyperref}
\usepackage[sort,nocompress]{cite}
\usepackage{float}
\usepackage{amsmath, amsthm, amssymb}
\usepackage{times}
\usepackage{color}
\usepackage{comment}
\usepackage[toc,page]{appendix}
\usepackage{verbatim}
\usepackage{enumerate}
\usepackage{cite}

\allowdisplaybreaks

\newcommand{\be}{\begin{equation}}
\newcommand{\ee}{\end{equation}}
\newcommand{\ba}{\begin{array}{l}}
\newcommand{\ea}{\end{array}}

\usepackage{MnSymbol,wasysym}

\newcommand{\C}{\mathbb C}
\newcommand{\R}{\mathbb R}

\def\ZZ{{\mathbb Z}}

\def\TT{{\mathbb T}}

\def\B{\mathcal B}

\theoremstyle{plain}

\newtheorem{Thm}{Theorem}[section]

\newtheorem{lem}[Thm]{Lemma}
\newtheorem{prop}[Thm]{Proposition}
\newtheorem{cor}[Thm]{Corollary}

\theoremstyle{definition}
\newtheorem{defi}[Thm]{Definition}

\theoremstyle{remark}
\newtheorem{rem}{Remark}

\numberwithin{equation}{section}

\newcommand{\Sym}{\mathrm{Sym}_2}
\newcommand{\Lop}{\mathcal L}
\newcommand{\Sop}{\mathcal S}
\newcommand{\DD}{\mathbb D}
\newcommand{\cD}{\mathcal D}
\newcommand{\cR}{\mathcal R}
\newcommand{\Div}{\operatorname{div}}
\newcommand{\tr}{\operatorname{tr}}
\newcommand{\dx}{\,dx}
\newcommand{\dt}{\,dt}
\newcommand{\dtau}{\,d\tau}
\newcommand{\ddt}{\frac{d}{dt}}

\title[Local Well-posedness of Hibler's Original Sea-Ice Model]{Local Well-posedness of Hibler's Original Sea-Ice Model}

\author[I.~Kukavica]{Igor Kukavica}
\address[I.~Kukavica]
{	Department of Mathematics  \\
University of Southern California\\
Los Angeles, CA 90089.} \email{kukavica@usc.edu}

\author[Q.~Lin]{Quyuan Lin}
\address[Q.~Lin]
{	School of Mathematical and Statistical Sciences \\
Clemson University\\
Clemson, SC 29634.} \email{quyuanl@clemson.edu}
\date{\today}

\begin{document}

\begin{abstract}
Hibler's viscous--plastic model is the principal model for sea-ice dynamics in climate studies. Its rheology is singular where the strain rate vanishes and degenerate elsewhere, which makes the analysis of the model without regularization challenging. We investigate the momentum equation with Hibler's ideal elliptical viscous-plastic law, without any regularization of the viscosities, on the two-dimensional torus, for constant ice thickness and compactness. For initial velocities in $H^s$, where $s\ge4$, whose strain rate vanishes nowhere, we establish local well-posedness, and we show that such velocities form an open and dense subset of~$H^s$. The main difficulty is to obtain a priori estimates in $H^s$, since the linearized stress operator is only positive semidefinite and the equation cannot be uniformly parabolic on the torus. To this end, we observe that the stress depends only on the direction $n$ of a rescaled strain rate, and that the constraint $|n|=1$ produces a cancellation at the top order, which yields control of $n$ in $L^2_tH^s_x$. We also provide a continuation criterion and show that the solution solves the momentum equation with Hibler's viscosity bounds as long as its strain rate stays between the corresponding thresholds. Finally, we show that the same cancellation yields an a priori estimate in $H^s$ for the fully coupled system when the equations for the thickness and compactness contain diffusion, as in Hibler's original formulation.
\end{abstract}

\maketitle

\vspace{0.5cm}


\vspace{0.5cm}

\section{Introduction}
\label{sec:intro}

Sea ice covers a large portion of the polar oceans and plays an
important role in the exchange of heat, moisture, and momentum
between the ocean and the atmosphere. On horizontal scales much
larger than the size of individual floes, the ice cover is described
as a two-dimensional continuum, which is driven by winds and ocean
currents and resisted by internal stresses arising from the
interaction of the floes. The dynamic-thermodynamic model proposed
by Hibler in 1979~\cite{Hibler1979}, which builds on the plastic
description of pack ice in~\cite{CoonEtAl1974}, is still the basis of most large-scale
sea-ice simulations; see the review~\cite{Feltham2008}.

\smallskip

\noindent
{\bf Hibler's viscous-plastic sea-ice model.}
Mathematically, the unknowns of Hibler's model are the horizontal ice
velocity $u=(u_1,u_2)$, the mean ice thickness $h\ge0$, that is,
the ice volume per unit area, and the ice compactness $A\in[0,1]$,
that is, the fraction of the area that is covered by thick ice. They
are governed by
\begin{align}
 m\bigl(\partial_tu+u\cdot\nabla u\bigr)
   &=\Div\sigma-mf_c\,k\times u+\tau_a+\tau_w-mg\nabla H,
   \label{eq:H-mom}\\
 \partial_th+\Div(hu)&=S_h+\mathcal K_1h, \label{eq:H-h}\\
 \partial_tA+\Div(Au)&=S_A+\mathcal K_2A. \label{eq:H-A}
\end{align}
Here $m=\rho h$ is the ice mass per unit area, where $\rho$ is the
density of ice, so that the left-hand side of \eqref{eq:H-mom}
represents the inertia of the ice, including the advection of
momentum. The term $\Div\sigma$ is the force due to the internal ice
stress $\sigma$, a symmetric $2\times2$ tensor (the stress
integrated over the thickness of the ice), which is determined by the
constitutive law \eqref{eq:H-sigma}--\eqref{eq:H-P} below. The term
$-mf_c\,k\times u$ is the Coriolis force, where $f_c$ is the
Coriolis parameter and $k$ is the unit vector normal to the
surface, so that $k\times u=(-u_2,u_1)$. The terms $\tau_a$ and
$\tau_w$ are the stresses exerted on the ice by the wind and by the
ocean, respectively, and they are given by the quadratic drag laws
\begin{equation}\label{eq:H-drag}
 \tau_a=\rho_aC_a|U_a|\,R_{\phi}U_a\qquad\text{and}\qquad
 \tau_w=\rho_wC_w|U_w-u|\,R_{\theta}(U_w-u),
\end{equation}
where $U_a$ is the geostrophic wind, $U_w$ is the geostrophic
ocean current, $\rho_a$ and $\rho_w$ are the densities of air and
water, $C_a$ and $C_w$ are drag coefficients, and $R_\phi$ and
$R_\theta$ denote the rotations by the turning angles $\phi$ and~$\theta$. Finally, $-mg\nabla H$ is the force due to the tilt of
the sea surface, where $g$ is the gravitational acceleration and
$H$ is the dynamic height of the sea surface. Equations
\eqref{eq:H-h} and \eqref{eq:H-A} express the conservation of ice
volume and of ice-covered area, respectively. The terms $S_h$ and
$S_A$ are thermodynamic sources describing the growth and melt of
ice, and the compactness is subject to the constraint $A\le1$. The
explicit forms of $S_h$ and $S_A$ can be found in
\cite{Hibler1979}, and they play no role in this paper. The terms
$\mathcal K_1h$ and $\mathcal K_2A$ are the diffusion terms in the
equations for $h$ and $A$ in \cite{Hibler1979}; see equations~(13)
and~(14) there. They consist of a harmonic and a biharmonic part, that
is,
\[
 \mathcal K_i=\nu_i\Delta_x-\mu_i\Delta_x^2,\qquad i=1,2,
\]
with constants $\nu_i,\mu_i\ge0$, where the signs are such that both
parts are dissipative. Here $\Delta_x=\partial_1^2+\partial_2^2$
denotes the Laplacian; we reserve the symbol $\Delta$ for the quantity
\eqref{eq:H-Delta} below. According to \cite{Hibler1979}, the
diffusion terms are small, they were added for numerical stability,
and their coefficients depend on the grid and are smaller for finer
grids; in the standard simulation there, with the grid size
$125\,\mathrm{km}$, the harmonic and the biharmonic coefficients are
$5\times10^{2}\,\mathrm{m^2\,s^{-1}}$ and
$7.81\times10^{12}\,\mathrm{m^4\,s^{-1}}$. These terms are not needed
for our main results, in which $h$ and $A$ are constant, but they are
essential for the coupled system; see (D3) and
Theorem~\ref{thm:coupled} below.

The system is closed by a constitutive law for the stress. Denote by
\[
 \DD u=\frac12\bigl(\nabla u+\nabla u^{\mathsf T}\bigr)
\]
the strain-rate tensor, with entries
$D_{ij}=\tfrac12(\partial_ju_i+\partial_iu_j)$, which are denoted by
$\dot\varepsilon_{ij}$ in~\cite{Hibler1979}.
Hibler's ideal, unregularized viscous-plastic (VP) law is given by
\begin{align}
 \sigma&=2\eta\,\DD u+(\zeta-\eta)(\Div u)I-\frac P2I,
   \label{eq:H-sigma}\\
 \zeta&=\frac{P}{2\Delta}\qquad\text{and}\qquad \eta=\frac{\zeta}{e^2},
   \label{eq:H-visc}\\
 \Delta&=\Bigl((D_{11}^2+D_{22}^2)
   (1+e^{-2})+4e^{-2}D_{12}^2
   +2D_{11}D_{22}(1-e^{-2})\Bigr)^{1/2},
   \label{eq:H-Delta}\\
 P&=P^*h\exp(-c_*(1-A)). \label{eq:H-P}
\end{align}
Here, $I$ is the identity matrix, $\zeta$ and $\eta$ are the
nonlinear bulk and shear viscosities, respectively, $P$ is the ice
strength, and $e>1$, $P^*>0$, and $c_*>0$ are empirical
constants; in \cite{Hibler1979}, $e=2$ and $c_*=20$. Following
\cite{Hibler1979}, we use $e$ to denote the constant in
\eqref{eq:H-visc}--\eqref{eq:H-Delta} throughout this paper, while the
exponential function is written as~$\exp$.

Although \eqref{eq:H-sigma}--\eqref{eq:H-Delta} has the form of the
constitutive law of a compressible viscous fluid, it describes a
plastic material. Indeed, the viscosities \eqref{eq:H-visc} are
proportional to $1/\Delta$, so that the stress does not depend on the
magnitude of the strain rate. More precisely, Lemma~\ref{lem:algebra}
shows that, whenever $\DD u\ne0$, the eigenvalues $\sigma_1$ and
$\sigma_2$ of $\sigma$, called the principal stresses, satisfy
\begin{equation}\label{eq:H-ellipse}
 (\sigma_1+\sigma_2+P)^2+e^2(\sigma_1-\sigma_2)^2=P^2 .
\end{equation}
This is the equation of an ellipse in the $(\sigma_1,\sigma_2)$-plane,
which is called the yield curve. The strength $P$ determines its size,
and the constant $e$ is the ratio of its axes.

When the strain rate tends to zero, the viscosities
\eqref{eq:H-visc} become infinite. For this reason, they are bounded
from above in \cite{Hibler1979}:
\begin{equation}\label{eq:H-cap}
 \zeta=\min\Bigl\{\frac{P}{2\Delta},\zeta_{\max}\Bigr\}
 \qquad\text{and}\qquad
 \eta=\frac{\zeta}{e^2},
 \qquad\text{where}\qquad
 \zeta_{\max}=\frac{P}{2\Delta_{\min}},
\end{equation}
with a very small threshold $\Delta_{\min}>0$; in
\cite{Hibler1979}, $\zeta_{\max}=2.5\times10^8\,P$ in SI units, that
is, $\Delta_{\min}=2\times10^{-9}\,\mathrm{s}^{-1}$. We refer to
\eqref{eq:H-cap} as the \emph{upper-capped law}. In this law, the ice
behaves like a linear, very viscous fluid when $\Delta<\Delta_{\min}$,
while \eqref{eq:H-cap} coincides with \eqref{eq:H-visc} in the plastic
regime $\Delta\ge\Delta_{\min}$ of this law.

In addition, Hibler's original prescription \cite{Hibler1979}
includes a positive lower bound $\zeta_{\min}$ for the viscosity;
see also \cite{HunkeDukowicz1997}. With both bounds, the viscosities
are given by
\begin{equation}\label{eq:H-cap2}
 \zeta=\max\Bigl\{\min\Bigl\{\frac{P}{2\Delta},\zeta_{\max}\Bigr\},
   \zeta_{\min}\Bigr\}\qquad\text{and}\qquad
 \eta=\frac{\zeta}{e^2},
\end{equation}
and we refer to \eqref{eq:H-cap2} as the \emph{two-sided capped law}.
Since $\zeta_{\min}$ is a fixed constant, the lower bound is active
where $\Delta>\Delta_{\max}:=P/(2\zeta_{\min})$, that is, at large
strain rates or where the ice is weak. If
$\Delta_{\min}\le\Delta_{\max}$, then \eqref{eq:H-cap2} coincides
with \eqref{eq:H-visc} for
$\Delta_{\min}\le\Delta\le\Delta_{\max}$.

\smallskip

\noindent
{\bf Literature review.}
In applications, the singularity of the viscosities at vanishing
strain rate is removed by a regularization.
Besides the bound \eqref{eq:H-cap}, smooth variants are also in use,
for instance, the replacement of $\Delta$ by
$\sqrt{\Delta^2+\Delta_{\min}^2}$ \cite{KreyscherEtAl2000}. The
regularized momentum equation is very stiff, and its numerical
solution has motivated the development of implicit solvers
\cite{ZhangHibler1997,LemieuxEtAl2010,MehlmannRichter2017}, as well
as the elastic-viscous-plastic (EVP) model introduced in
\cite{HunkeDukowicz1997}, in which an artificial elastic term turns
the constitutive law into an evolution equation for the stress.

The stability of the VP rheology has also been investigated. The
short-wave instability of the VP rheology was studied in
\cite{GrayKillworth1995}. In \cite{Gray1999}, the author identified
the loss of hyperbolicity of the coupled system in one-dimensional
(uniaxial) divergent flow; see (D3) below. Variants with pressure
replacement and with a tensile cutoff were examined in
\cite{GubaLorenzSulsky2013}, where the conclusions depend on the
variant and on the flow regime; in particular, the two-dimensional
analysis without the tensile cutoff was inconclusive. A one-dimensional linear
analysis of regularized models can be found in
\cite{ChattaKhouiderKesri2023}, and the two-dimensional
frozen-coefficient linearized equations were studied in
\cite{ChattaKhouider2026} by combining analysis with numerical
exploration.

Regarding rigorous well-posedness results, the authors in
\cite{BrandtEtAl2022} regularized the denominator $\Delta$, included
diffusion in the thickness and compactness equations, and obtained
local strong well-posedness and global results near equilibria. In
\cite{LiuThomasTiti2022}, the transport equations were kept, while a
simplified and regularized rheology was used; estimates uniform in
the regularization parameter and the original rheology were left open
there. The
parabolic-hyperbolic system with a strictly positive regularization
of $\Delta$ was treated in \cite{Brandt2025} by means of Lagrangian
coordinates and maximal regularity. The coupling of a regularized
version of the model, with diffusion in the thickness and compactness
equations, with the primitive equations of the ocean and the atmosphere
was analyzed in~\cite{BinzBrandtHieber2022}. More recently, energy-driven
solutions of the unregularized momentum equation without advection
were constructed in \cite{DenkGmeinederHieber2025} by using functions
of bounded deformation. In \cite{DingelDisser2025}, the global
existence and uniqueness of weak solutions were proved for the
momentum equation without advection, with local cutoffs at small and
large strain rates which leave the plastic law unchanged between the
cutoffs. The unregularized momentum equation without advection was
also studied in \cite{Schneider2026}, for a prescribed mass and
strength which may depend on time and may vanish. There, global weak
solutions, defined by a variational inequality, were obtained by a
time discretization, with the coercivity provided by the ocean drag,
and their uniqueness was proved when the strength does not depend on
time; the coupling with the equations for $h$ and $A$ is stated as the
main open problem. A one-dimensional plastic Burgers equation with
advection was studied in \cite{LiuThomasTiti2026}, where $\mathrm{BV}$
solutions were obtained through a plastic limit.

For the EVP model, global well-posedness
with a fixed positive Voigt parameter and without a strain-rate cutoff
was established in \cite{BoutrosEtAl2026}; the model considered there
has an independent evolution equation for the stress, and its
momentum equation has no advective term. In the subsequent work
\cite{BoutrosEtAlKelvinVoigt2026}, a positive Voigt regularization was
placed in the momentum equation, and local well-posedness with
advection and global well-posedness without advection were proved.

\smallskip

\noindent
{\bf Structure of the rheology and mathematical difficulties.}
The structure of \eqref{eq:H-sigma}--\eqref{eq:H-Delta} is best seen
in the following notation. Let $\Sym$ be the space of symmetric
$2\times2$ matrices with the Frobenius inner product
$M:H=\sum_{i,j}M_{ij}H_{ij}$, and denote by
$M^\circ=M-\frac12(\tr M)I$ the trace-free part of~$M$. We set
\begin{equation}\label{eq:Ld}
 \Lop M=2e^{-2}M^\circ+(\tr M)I\qquad\text{and}\qquad
 d(M)=\sqrt{M:\Lop M}
     =\sqrt{2e^{-2}|M^\circ|^2+(\tr M)^2}.
\end{equation}
Then $\Delta=d(\DD u)$, and
\eqref{eq:H-sigma}--\eqref{eq:H-visc} can be written as
\begin{equation}\label{eq:sigma-compact}
 \sigma=\frac P2\left(\frac{\Lop\,\DD u}{d(\DD u)}-I\right).
\end{equation}
Since $d$ is a norm on $\Sym$, the right-hand side is homogeneous
of degree zero in~$\DD u$, i.e., the stress depends on the direction
of the strain rate, but not on its magnitude. This leads to three
difficulties.

\smallskip

\noindent
\emph{(D1) Singularity at vanishing strain rate.}
The formula \eqref{eq:sigma-compact} is not defined where $\DD u=0$,
and the stress has no limit as $\DD u\to0$. For example, for every
$c>0$, we have $\sigma=0$ if $\DD u=cI$ (isotropic divergence) and
$\sigma=-PI$ if $\DD u=-cI$ (isotropic convergence). In addition, the
derivative of the stress with respect to the strain rate is of size
$P/\Delta$ by Lemma~\ref{lem:derivative}\,(i). Viewed as a quasilinear
second-order system for~$u$, the momentum equation thus has
coefficients which are unbounded near the zeros of the strain rate.

From the physical point of view, the ice moves as a rigid body where
$\DD u=0$, and the stress is not determined by the strain rate there.
When such rigid zones are present, the model has to be interpreted as
a differential inclusion or a variational inequality, as for Bingham
fluids \cite{DuvautLions1976}. The boundaries of the rigid zones are
then free boundaries, and one cannot expect the velocity to be smooth
across them. This is the reason for the upper cap \eqref{eq:H-cap}
and for the smooth regularizations used in numerical models. We take
a different route: we keep \eqref{eq:sigma-compact} unchanged and
restrict ourselves to flows whose strain rate vanishes nowhere. All
our estimates therefore depend on a positive lower bound for~$\Delta$.

\smallskip

\noindent
\emph{(D2) Degeneracy away from zero.}
The second difficulty is present even where $\DD u\ne0$. Since
\eqref{eq:sigma-compact} is homogeneous, the derivative of the stress
with respect to the strain rate vanishes in the direction of the
strain rate itself. Thus, it is only positive semidefinite, with a
one-dimensional kernel; see Lemma~\ref{lem:derivative}\,(i). By
Lemma~\ref{lem:derivative}\,(ii), the operator $u\mapsto\Div\sigma$
is elliptic at a point if and only if $\det\DD u>0$ there, which, by
Remark~\ref{rem:torus}, cannot hold everywhere for a periodic velocity
field. The momentum equation is therefore a degenerate parabolic
system for all data, and the standard theory of uniformly parabolic
systems does not apply directly. We
emphasize that, for this reason, the dissipation in the energy estimate
in $H^s$ does not yield control of all the derivatives of $u$ of
order $s+1$, in contrast to the uniformly parabolic case; see the
strategy of the proof below.

\smallskip

\noindent
\emph{(D3) Coupling with the transported strength.}
In the full model, the strength $P$ depends on $h$ and~$A$. Without
the diffusion terms in \eqref{eq:H-h}--\eqref{eq:H-A}, these
quantities are transported by the flow, with no smoothing. As
observed in \cite{GrayKillworth1995,Gray1999}, in uniaxial divergent
flow this coupling leads to nonreal characteristic speeds, and
perturbations grow at a rate proportional to their frequency. The
formal computation in Section~\ref{sec:coupled} shows that the
linearization with frozen coefficients has the same property in two
dimensions, at every point where $\Div u>0$ and $\det\DD u\le0$. On
the torus, such points exist whenever the strain rate vanishes
nowhere and the divergence is not identically zero, so that a lower
bound on the strain rate does not remove this mechanism. With
diffusion in the equations for $h$ and $A$, however, the growth rate
of these perturbations is bounded uniformly in the frequency.

\smallskip

Our main results deal with (D1) and (D2). There, the thickness and
the compactness are constant, so that (D3) is absent; see assumption
(A1) below and the discussion after it. As for (D3), we show that the
diffusion in the equations for $h$ and $A$ suffices for an a priori
estimate of the coupled system in $H^s$, again without any
regularization of the rheology; see Theorem~\ref{thm:coupled} below.

\smallskip

\noindent
{\bf Main results.}
We study \eqref{eq:H-mom} with the rheology
\eqref{eq:H-sigma}--\eqref{eq:H-Delta} under the following
assumptions.
\begin{enumerate}[({A}1)]
\item \emph{Constant thickness and compactness.} We fix constants
$h_0>0$ and $A_0\in(0,1]$, set $h\equiv h_0$ and
$A\equiv A_0$ in \eqref{eq:H-mom} and \eqref{eq:H-P}, and discard
\eqref{eq:H-h}--\eqref{eq:H-A}. Thus, the mass $m=\rho h_0$ and the
strength $P=P^*h_0\exp(-c_*(1-A_0))$ are positive constants.
\item \emph{No external forces:} $f_c=0$, $\tau_a=\tau_w=0$, and
$\nabla H=0$.
\item \emph{Periodic setting:} the spatial domain is the torus
$\TT^2=(\R/2\pi\ZZ)^2$.
\item \emph{No regularization:} the rheology
\eqref{eq:H-sigma}--\eqref{eq:H-Delta} is used as it stands, without
a bound on the viscosities.
\end{enumerate}
Regarding (A1): For results on $h$ and $A$ evolving, see
Section~\ref{sec:coupled}. In
Sections~\ref{sec:intro}--\ref{sec:proofs}, we adopt assumption (A1)
for three reasons. 
First, it removes the difficulty (D3), because of which we do not
expect the coupled system to be well-posed in Sobolev spaces when the
rheology is not regularized and the diffusion terms in the equations
for $h$ and $A$ are omitted. In agreement with this, among the works
discussed above, well-posedness results for the coupled system have
been obtained only with a regularization of the rheology. Second, the
same simplification is made in several recent analytical works. The
equations for $h$ and $A$ are not included in
\cite{BoutrosEtAl2026,DenkGmeinederHieber2025,DingelDisser2025,LiuThomasTiti2026,Schneider2026}.
In these works, the mass and the strength are constant, except in
\cite{DingelDisser2025}, where the strength is a given function, and
in \cite{Schneider2026}, where both are given functions.
Third, as pointed out in \cite{DenkGmeinederHieber2025}, a constant
mass is physically reasonable at least on short time intervals, and
our results are local in time. Assumption (A2) is made only
for simplicity.

In Sections~\ref{sec:intro}--\ref{sec:proofs}, $P$ is constant, and we
have $\Div(PI)=0$. Thanks to \eqref{eq:sigma-compact}, the momentum
equation becomes
\begin{equation}\label{eq:main}
 \partial_tu+u\cdot\nabla u
 =\kappa\,\Div\left(\frac{\Lop\,\DD u}{d(\DD u)}\right),
 \qquad\text{where}\qquad \kappa=\frac{P}{2m}>0,
\end{equation}
for $u:[0,T]\times\TT^2\to\R^2$. Let $\Sop=\Lop^{1/2}$ be the
positive square root of $\Lop$ on $\Sym$, that is,
$\Sop M=\sqrt2\,e^{-1}M^\circ+\frac{1}{\sqrt2}(\tr M)I$. We
introduce the rescaled strain rate $Q$, its magnitude $r$, and its
direction $n$:
\begin{equation}\label{eq:Qrn}
 Q=\Sop\,\DD u,\qquad r=|Q|=d(\DD u),\qquad\text{and}\qquad n=\frac Qr ,
\end{equation}
where $|\cdot|$ denotes the Frobenius norm. Wherever $r>0$, the
field $n$ takes values in the unit sphere of $\Sym$, and
\eqref{eq:main} is equivalent to
\begin{equation}\label{eq:main-n}
 \partial_tu+u\cdot\nabla u=\kappa\,\Div(\Sop n).
\end{equation}
When it is necessary to indicate the dependence on $u$, we write
$Q[u]$, $r[u]$, and~$n[u]$.

\begin{defi}\label{def:solution}
Let $T>0$. A \emph{solution of \eqref{eq:main} on $[0,T]$} is a
vector field $u\in C([0,T];H^3)$ such that
$d(\DD u)>0$ on $[0,T]\times\TT^2$ and \eqref{eq:main} holds in the
sense of distributions on $(0,T)\times\TT^2$.
\end{defi}

For such $u$, the strain rate $\DD u$ is continuous on
$[0,T]\times\TT^2$, so that $d(\DD u)$ is bounded from below by a positive
constant. Given $s\ge3$, $M>0$, and $d_*>0$, we denote
\begin{equation}\label{eq:class-B}
 \B_s(M,d_*)=\Bigl\{\phi\in H^s:\ \|\phi\|_{H^s}\le M,\
 \min_{x\in\TT^2}d(\DD\phi(x))\ge d_*\Bigr\}.
\end{equation}
Our first result is the local well-posedness of \eqref{eq:main}.

\begin{Thm}\label{thm:main}
Let $e>1$, $\kappa>0$, and let $s\ge4$ be an integer. For every
$M>0$ and $d_*>0$, there exist $T>0$ and $C>0$, depending only
on $s,e,\kappa,M$, and $d_*$, with the following properties. For
every $u_0\in\B_s(M,d_*)$, equation \eqref{eq:main} has a unique
solution $u$ on $[0,T]$ with $u(0)=u_0$. This solution satisfies
\[
 u\in L^\infty(0,T;H^s)\cap C([0,T];H^{s-1}),\qquad
 \partial_tu\in L^2(0,T;H^{s-1}),\qquad\text{and}\qquad
 n\in L^2(0,T;H^s),
\]
as well as
\begin{gather}
 d(\DD u)\ge\tfrac12d_*\qquad\text{on }\,\,[0,T]\times\TT^2,
   \label{eq:reg-gap}\\
 \sup_{0\le t\le T}\|u(t)\|_{H^s}\le2(1+M)
  \qquad\text{and}\qquad
  \int_0^T\|n(t)\|_{H^s}^2\dt\le C. \label{eq:reg-R}
\end{gather}
Moreover, the solutions $u$ and $v$ with initial values
$u_0,v_0\in\B_s(M,d_*)$ satisfy
\begin{equation}\label{eq:lipschitz}
 \sup_{0\le t\le T}\|u(t)-v(t)\|_{L^2}\le C\|u_0-v_0\|_{L^2}
 \qquad\text{and}\qquad
 \sup_{0\le t\le T}\|u(t)-v(t)\|_{H^{s-1}}
 \le C\|u_0-v_0\|_{L^2}^{1/s}.
\end{equation}
Finally, if $u_0\in H^k$ for an integer $k>s$, then
$u\in L^\infty(0,T;H^k)\cap C([0,T];H^{k-1})$ and
$n\in L^2(0,T;H^k)$ on the same interval~$[0,T]$. In particular,
$u\in C^\infty([0,T]\times\TT^2)$ if $u_0$ is smooth.
\end{Thm}

Since $u\in L^\infty(0,T;H^s)\cap C([0,T];H^{s-1})$, the solution is
weakly continuous in time with values in~$H^s$. In particular,
$u(t)\in H^s$ for every $t\in[0,T]$, and the supremum in
\eqref{eq:reg-R} is taken over all $t\in[0,T]$. The solution is in
fact continuous in time with values in $H^s$ and depends continuously
on the data in~$H^s$. This does not follow from the standard
arguments used in the proof of Theorem~\ref{thm:main}; it requires an
additional estimate, which is described in Remark~\ref{rem:strong}.

Thanks to the uniqueness statement, the solutions given by
Theorem~\ref{thm:main} can be continued to a maximal interval of
existence. Our second result describes how a solution can cease to
exist.

\begin{Thm}\label{thm:continuation}
Let $s\ge4$ be an integer, let $u_0\in H^s$ satisfy
$\min_{\TT^2}d(\DD u_0)>0$, and let $T^*\in(0,\infty]$ be the
supremum of all $T>0$ for which \eqref{eq:main} has a solution
$u\in L^\infty(0,T;H^s)$ on $[0,T]$ with $u(0)=u_0$. If
$T^*<\infty$, then the corresponding maximal solution $u$ on
$[0,T^*)$ satisfies
\begin{equation}\label{eq:blowup}
 \liminf_{t\to T^*}\,\min_{x\in\TT^2}d(\DD u(t,x))=0
 \qquad\text{or}\qquad
 \limsup_{t\to T^*}\|u(t)\|_{W^{2,\infty}}=\infty .
\end{equation}
\end{Thm}

Thus, a solution can cease to exist in only two ways: its strain rate
approaches zero at some point, or the second derivatives of the
velocity become unbounded. Higher norms play no role.

Next, we relate Theorem~\ref{thm:main} to the capped laws
\eqref{eq:H-cap} and \eqref{eq:H-cap2}. Under assumptions
(A1)--(A3), the threshold $\Delta_{\max}=P/(2\zeta_{\min})$ is a
constant, and with the two-sided capped law \eqref{eq:H-cap2} in
place of \eqref{eq:H-visc}, the momentum equation reads
\begin{equation}\label{eq:cap-eq}
 \partial_tu+u\cdot\nabla u
 =\kappa\,\Div\left(
   \frac{\Lop\,\DD u}
        {\min\bigl\{\max\{d(\DD u),\Delta_{\min}\},\Delta_{\max}\bigr\}}
   \right).
\end{equation}
We also allow $\Delta_{\max}=\infty$, which corresponds to
$\zeta_{\min}=0$, that is, to the upper-capped law \eqref{eq:H-cap};
in this case, the denominator in \eqref{eq:cap-eq} is
$\max\{d(\DD u),\Delta_{\min}\}$.

\begin{cor}\label{cor:hibler}
There is an absolute constant $c_0>0$ with the following property.
Let $s$, $M$, $d_*$, $T$ be as in Theorem~\ref{thm:main},
let $u_0\in\B_s(M,d_*)$, and let $u$ be the solution of
\eqref{eq:main} given by Theorem~\ref{thm:main}. If
\begin{equation}\label{eq:two-sided-cond}
 0<\Delta_{\min}\le\tfrac12d_*\qquad\text{and}\qquad
 c_0(1+M)\le\Delta_{\max}\le\infty,
\end{equation}
then $u$ is the unique solution of \eqref{eq:cap-eq} in
$C([0,T];H^3)$ with initial value~$u_0$.
\end{cor}

Therefore, under \eqref{eq:two-sided-cond}, the momentum equation with
the viscosity bounds of \cite{Hibler1979} and constant thickness and
compactness is locally well-posed, and its solution depends on
neither cutoff. For the upper-capped law, only the condition
$0<\Delta_{\min}\le d_*/2$ is needed.

Finally, the condition on the initial strain rate in
Theorem~\ref{thm:main} holds for generic data.

\begin{prop}\label{prop:generic}
Let $s\ge4$ be an integer. The set of all $\phi\in H^s$
with $\min_{\TT^2}d(\DD\phi)>0$ is open and dense in~$H^s$.
\end{prop}

\smallskip

\noindent
{\bf The coupled system with diffusion.}
Now we return to the system in which the thickness and the
compactness evolve, and to the difficulty (D3). Recall that the
equations for $h$ and $A$ in \cite{Hibler1979} contain the diffusion
terms $\mathcal K_1h$ and $\mathcal K_2A$. In \cite{Hibler1979}, these
terms are viewed primarily as a numerical device, although it is
remarked there that some diffusion due to random effects may actually
be present in the ice \cite[p.~822]{Hibler1979}. In the description of
the numerical scheme, it is also noted that they make the system
linearly stable and prevent the buildup of nonlinear instabilities
\cite[p.~823]{Hibler1979}. Our last result shows that the same terms
are also significant for the analysis of the equations:
in their presence, the cancellation behind Theorem~\ref{thm:main}
provides an a priori estimate in $H^s$ for the coupled system, again
without any regularization of the rheology, whereas without them the
linearization with frozen coefficients is ill-posed in divergent flow;
see (D3).

We consider \eqref{eq:H-mom}--\eqref{eq:H-A} with the rheology
\eqref{eq:H-sigma}--\eqref{eq:H-P} under assumptions (A2)--(A4) and
without thermodynamic sources, that is, with $S_h=S_A=0$. Dividing
\eqref{eq:H-mom} by $m=\rho h$ and using \eqref{eq:H-P} and
\eqref{eq:sigma-compact}, we obtain the system
\begin{equation}\label{eq:coupled}
\begin{aligned}
 \partial_tu+u\cdot\nabla u
  &=\kappa(A)\bigl(\Div(\Sop n)+(\Sop n-I)\nabla q\bigr),\\
 \partial_th+\Div(hu)&=\nu_1\Delta_xh-\mu_1\Delta_x^2h,\\
 \partial_tA+\Div(Au)&=\nu_2\Delta_xA-\mu_2\Delta_x^2A,
\end{aligned}
\end{equation}
where
\begin{equation}\label{eq:kappa-q}
 \kappa(A)=\kappa_*\exp(-c_*(1-A)),\qquad
 \kappa_*=\frac{P^*}{2\rho},\qquad\text{and}\qquad
 q=\log h+c_*A ;
\end{equation}
see the beginning of Section~\ref{sec:coupled} for the derivation.
Here $n$ is given by \eqref{eq:Qrn}. When $h$ and $A$ are replaced by
constants, the first equation in \eqref{eq:coupled} becomes
\eqref{eq:main-n}. By a \emph{smooth solution} of \eqref{eq:coupled}
on an interval $\mathcal I$ we mean a triple
$(u,h,A)\in C^\infty(\mathcal I\times\TT^2)$ with $d(\DD u)>0$ and
$h>0$ on $\mathcal I\times\TT^2$ that satisfies \eqref{eq:coupled}.

\begin{Thm}\label{thm:coupled}
Let $e>1$, $\kappa_*>0$, and $c_*>0$, let $\nu_i,\mu_i\ge0$ satisfy
$\nu_i+\mu_i>0$ for $i=1,2$, and let $s\ge4$ be an integer. For every
$M>0$, $d_*>0$, and $h_*>0$, there exist $T>0$ and $C>0$, depending
only on $s,e,\kappa_*,c_*,\nu_1,\nu_2,\mu_1,\mu_2,M,d_*$, and $h_*$,
with the following property. Let $T_1>0$, and let $(u,h,A)$ be a
smooth solution of \eqref{eq:coupled} on $[0,T_1]$ such that
\begin{equation}\label{eq:coupled-data}
 \|u(0)\|_{H^s}^2+\|h(0)\|_{H^s}^2+\|A(0)\|_{H^s}^2\le M^2,\qquad
 \min_{\TT^2}d(\DD u(0))\ge d_*,\qquad\text{and}\qquad
 \min_{\TT^2}h(0)\ge h_* .
\end{equation}
Then, with $T_0=\min\{T,T_1\}$, we have $d(\DD u)\ge\frac12d_*$ and
$h\ge\frac12h_*$ on $[0,T_0]\times\TT^2$, and
\begin{equation}\label{eq:coupled-bound}
\begin{aligned}
 &\sup_{0\le t\le T_0}\bigl(\|u\|_{H^s}^2+\|h\|_{H^s}^2
   +\|A\|_{H^s}^2\bigr)\\
 &\qquad+\int_0^{T_0}\bigl(\|n\|_{H^s}^2+\|\nabla h\|_{H^s}^2
   +\|\nabla A\|_{H^s}^2+\mu_1\|\Delta_xh\|_{H^s}^2
   +\mu_2\|\Delta_xA\|_{H^s}^2\bigr)\dt\le C .
\end{aligned}
\end{equation}
\end{Thm}

Theorem~\ref{thm:coupled} is an a priori estimate. We note, however, that with this estimate
at hand it is not difficult to construct solutions, by applying the
estimates of Section~\ref{sec:coupled} to Galerkin approximations of
\eqref{eq:coupled}, as in Section~\ref{sec:existence}. Apart from
assumptions (A2)--(A4) and the
omission of the thermodynamic sources and of the constraint $A\le1$,
\eqref{eq:coupled} is the system of \cite{Hibler1979}, including its
diffusion terms. In comparison, the coupled
system with diffusion was treated in \cite{BrandtEtAl2022} with a
regularized denominator~$\Delta$. The diffusion is essential for our
argument: each of the equations for $h$ and $A$ has to contain a
harmonic or a biharmonic term, and the constants obtained in the proof
degenerate as $\nu_1+\mu_1\to0$ or $\nu_2+\mu_2\to0$, in accordance
with (D3). Note also that $h$ and $A$ are estimated
in the same space $H^s$ as~$u$.

\smallskip

\noindent
{\bf Strategy of the proof.}
The proof of Theorem~\ref{thm:main} has three parts: an energy
estimate in $H^k$, a lower bound for the strain rate, and the
construction of the solution. The energy estimate holds for every
integer $k\ge0$; we apply it with $k=s$ and, to propagate higher
regularity, with $k>s$. The degeneracy (D2) enters the first and
the third part, and the singularity (D1) the second.

For the energy estimate, we use the form \eqref{eq:main-n} of the
equation, where the stress depends only on the direction $n$ of the
rescaled strain rate. Because of (D2), the linearized stress
operator is only positive semidefinite, so that \emph{the energy method
does not provide an additional derivative of the velocity}. The main
idea is
a cancellation in the high-order energy estimates.
When we apply $\partial^\alpha$ to \eqref{eq:main-n} and take the
inner product with $\partial^\alpha u$, the stress contributes
$-\kappa\int\partial^\alpha Q:\partial^\alpha n\dx$ to the energy
balance. Since $Q=rn$, we have
\[
 \partial^\alpha Q=r\,\partial^\alpha n+(\partial^\alpha r)\,n
 +\text{lower-order terms}.
\]
The first term gives the dissipation $\int r|\partial^\alpha n|^2\dx$.
The second term contains $|\alpha|+1$ derivatives of $u$, one more
than the energy controls, but it is multiplied by
$n:\partial^\alpha n$. Differentiating $|n|^2=1$, we see that this
factor involves only derivatives of $n$ of order at most~$|\alpha|-1$,
so one integration by parts removes the extra derivative from~$r$.
We obtain (Proposition~\ref{prop:energy})
\[
 \ddt\|u\|_{H^k}^2+\kappa\delta\|n\|_{H^k}^2
 \le C\bigl(1+\|u\|_{H^k}^2\bigr),
\]
where $\delta$ is a lower bound for $r$ and $C$ depends only on $k$,
$e$, $\kappa$, $\delta$, and $\|u\|_{W^{2,\infty}}$. This estimate controls one more
derivative of $n$ than the energy.

The constants in this estimate depend on~$\delta$, as (D1) suggests,
and we therefore need to keep the strain rate away from zero. To this
end, we use the equation and the bound for $n$ in $L^2(0,T;H^s)$,
which give $\|u(t)-u_0\|_{H^{s-1}}\le C(t+\sqrt t)$ and thus the
required lower bound on a short time interval.

Once these bounds are available, the solution is constructed by the
Galerkin method and a compactness argument, while the uniqueness and
the stability in $L^2$ follow from the monotonicity of the stress,
which we use in the form of the identity \eqref{eq:two-point}.
Because of (D2), this construction
gives $u\in L^\infty(0,T;H^s)$, but not $u\in C([0,T];H^s)$; see
Remark~\ref{rem:strong}.

For the coupled system \eqref{eq:coupled}, we combine the energy
estimate for the velocity with parabolic estimates for $h$ and~$A$.
Since the coefficient $\kappa(A)$ of the stress term is no longer
constant, the cancellation described above is needed in a weighted
form (Lemma~\ref{lem:coercivity-w}). The instability in (D3) comes
from the term with $\nabla q$ in the momentum equation and from the
terms $h\,\Div u$ and $A\,\Div u$ in the other two equations, which
contain one derivative more than the energy controls. The dissipation
due to the diffusion controls the first of them, and it allows us to
move the derivative from $u$ to $h$ and $A$ in the others.

\smallskip

\noindent
{\bf Organization of the paper.}
The paper is organized as follows. In Section~\ref{sec:prelim}, we
collect the notation, the algebraic properties of the rheology, and
the calculus inequalities used in the proofs. In
Section~\ref{sec:apriori}, we establish the coercivity lemma and
the high-order energy estimate. Section~\ref{sec:existence} is devoted
to the construction of solutions by the Galerkin method. In
Section~\ref{sec:proofs}, we prove the uniqueness and the stability in
$L^2$ and complete the proofs of Theorems~\ref{thm:main}
and~\ref{thm:continuation}, Corollary~\ref{cor:hibler}, and
Proposition~\ref{prop:generic}. Finally, in
Section~\ref{sec:coupled}, we consider the coupled system: we present
the formal linear analysis behind (D3) and prove
Theorem~\ref{thm:coupled}.

\section{Preliminaries}
\label{sec:prelim}

Throughout the paper, $C$ stands for a positive constant whose value
may change from line to line. When we need to indicate on which
quantities it depends, we write, for instance, $C_R$ or
$C(k,e,\delta,\Lambda)$.

\subsection{Notation}
We use the space $\Sym$, the Frobenius inner product $M:H$, and the
trace-free part $M^\circ$ introduced above, and we write
$|M|=(M:M)^{1/2}$. Since $M^\circ:I=0$ and $|I|^2=2$, we have
\begin{equation}\label{eq:orth}
 |M|^2=|M^\circ|^2+\tfrac12(\tr M)^2 .
\end{equation}
For $a,\xi\in\R^2$ we write
$a\odot\xi=\frac12(a\otimes\xi+\xi\otimes a)\in\Sym$.

All functions are defined on
$\TT^2=(\R/2\pi\ZZ)^2$. We write $\|\cdot\|_{L^p}$ for the norm of
$L^p(\TT^2)$, $\langle \cdot,\cdot\rangle$ for the inner product of $L^2(\TT^2)$,
and, for an integer $k\ge0$,
\[
 \|f\|_{H^k}^2=\sum_{|\alpha|\le k}\|\partial^\alpha f\|_{L^2}^2
 \qquad\text{and}\qquad
 \|f\|_{W^{k,\infty}}
  =\max_{|\alpha|\le k}\|\partial^\alpha f\|_{L^\infty}.
\]
For vector- and matrix-valued functions the norms are defined in the
same way, with the Euclidean and the Frobenius norm in place of the
absolute value, and
$\|\nabla f\|_{L^\infty}=\max_{i}\|\partial_if\|_{L^\infty}$.

\subsection{Algebraic properties of the rheology}

Recall the operator $\Lop$ and the function $d$ from
\eqref{eq:Ld}, and $\Sop M=\sqrt2\,e^{-1}M^\circ
+\frac{1}{\sqrt2}(\tr M)I$. The following lemma collects the
algebraic properties of the rheology that are used throughout the
paper.

\begin{lem}\label{lem:algebra}
\begin{enumerate}[\upshape (i)]
\item The operators $\Lop$ and $\Sop$ are self-adjoint and
positive definite on $\Sym$, $\Sop^2=\Lop$, and for all
$M\in\Sym$
\begin{equation}\label{eq:d-norm}
 d(M)=|\Sop M|\qquad\text{and}\qquad
 \frac{\sqrt2}{e}|M|\le d(M)\le\sqrt2|M| .
\end{equation}
In particular, $d$ is a norm on $\Sym$, and
\begin{equation}\label{eq:d-lip}
 |d(M_1)-d(M_2)|\le d(M_1-M_2)\le\sqrt2|M_1-M_2|,
 \qquad M_1,M_2\in\Sym .
\end{equation}
\item For $M\in\Sym\setminus\{0\}$ and $P>0$, let
\begin{equation}\label{eq:sigma-M}
 \sigma(M)=\frac P2\left(\frac{\Lop M}{d(M)}-I\right)
 \qquad\text{and}\qquad n=\frac{\Sop M}{|\Sop M|} .
\end{equation}
Then $\sigma(M)=\frac P2(\Sop n-I)$, $\sigma(cM)=\sigma(M)$ for
all $c>0$, and
\begin{equation}\label{eq:ellipse-inv}
 (\tr\sigma+P)^2+2e^2|\sigma^\circ|^2=P^2 .
\end{equation}
In terms of the principal stresses $\sigma_1,\sigma_2$ this is
\eqref{eq:H-ellipse}.
\item If $Q_i=r_in_i$ with $r_i>0$, $n_i\in\Sym$, and
$|n_i|=1$ for $i=1,2$, then
\begin{equation}\label{eq:two-point}
 (Q_1-Q_2):(n_1-n_2)=\frac{r_1+r_2}{2}|n_1-n_2|^2 .
\end{equation}
\end{enumerate}
\end{lem}

\begin{proof}
(i) The trace-free matrices and the multiples of $I$ are orthogonal
subspaces of $\Sym$, both invariant under $\Lop$ and~$\Sop$. On the
first one, $\Lop$ and $\Sop$ act as the multiplications by $2e^{-2}$
and $\sqrt2\,e^{-1}$, and on the second one, by $2$ and~$\sqrt2$.
This gives the first assertions, $d(M)^2=M:\Lop M=|\Sop M|^2$, and,
since $e>1$, the bounds in \eqref{eq:d-norm}. Then \eqref{eq:d-lip}
is the triangle inequality.

(ii) We have $\Lop M/d(M)=\Sop(\Sop M)/|\Sop M|=\Sop n$, and
the homogeneity is clear. Taking the trace-free part and the trace
of \eqref{eq:sigma-M}, we get
\[
 \sigma^\circ=\frac{P}{e^2d(M)}M^\circ\qquad\text{and}\qquad
 \tr\sigma+P=\frac{P}{d(M)}\tr M,
\]
so that $(\tr\sigma+P)^2+2e^2|\sigma^\circ|^2
=P^2d(M)^{-2}\bigl((\tr M)^2+2e^{-2}|M^\circ|^2\bigr)=P^2$. If
$\sigma_1,\sigma_2$ are the eigenvalues of $\sigma$, then
$\tr\sigma=\sigma_1+\sigma_2$ and, by \eqref{eq:orth},
$2|\sigma^\circ|^2=(\sigma_1-\sigma_2)^2$, which gives
\eqref{eq:H-ellipse}.

(iii) Since $|n_i|=1$,
\[
 (r_1n_1-r_2n_2):(n_1-n_2)=(r_1+r_2)(1-n_1:n_2)
 =\frac{r_1+r_2}{2}|n_1-n_2|^2 . \qedhere
\]
\end{proof}

In the next lemma, we compute the derivative $\C_M$ of the stress
with respect to the strain rate, which makes the difficulties (D1) and
(D2) from the introduction precise. Note that the linearization of
$u\mapsto\Div\sigma(\DD u)$ at a velocity field $u$ is
$v\mapsto\Div(\C_{\DD u}\DD v)$. This operator is called strongly
elliptic at a point if the Legendre-Hadamard condition \eqref{eq:LH}
holds there for $M=\DD u$ with some $c>0$.

\begin{lem}\label{lem:derivative}
Let $P>0$ and $M\in\Sym\setminus\{0\}$, and let
$n=\Sop M/|\Sop M|$.
\begin{enumerate}[\upshape (i)]
\item The map $\sigma$ in \eqref{eq:sigma-M} is smooth on
$\Sym\setminus\{0\}$, and its derivative at $M$ is
\begin{equation}\label{eq:C-M}
 \C_M=\frac{P}{2d(M)}\,\Sop\,\Pi_n^\perp\,\Sop,
 \qquad\text{where}\qquad \Pi_n^\perp H=H-(n:H)\,n .
\end{equation}
Consequently, $\C_M$ is self-adjoint,
\begin{equation}\label{eq:C-form}
 H:\C_MH=\frac{P}{2d(M)}|\Pi_n^\perp\Sop H|^2\ge0
 \qquad\text{for all }H\in\Sym,
\end{equation}
and the kernel of $\C_M$ is spanned by~$M$.
\item There is $c>0$ such that
\begin{equation}\label{eq:LH}
 (a\odot\xi):\C_M(a\odot\xi)\ge c|a|^2|\xi|^2
 \qquad\text{for all }a,\xi\in\R^2
\end{equation}
if and only if $\det M>0$. If $\det M\le0$, there are nonzero
$a,\xi\in\R^2$ such that $a\odot\xi=M$, and the left-hand side of
\eqref{eq:LH} vanishes for them.
\end{enumerate}
\end{lem}

\begin{proof}
(i) For $Q\ne0$ and $n=Q/|Q|$, the derivative of $Q\mapsto Q/|Q|$ in
the direction $K$ is $|Q|^{-1}\Pi_n^\perp K$. Since
$\sigma(M)=\frac P2(\Sop n-I)$ with $n=\Sop M/|\Sop M|$ and
$|\Sop M|=d(M)$, we get \eqref{eq:C-M} by the chain rule. Now,
$\Sop$ is self-adjoint and $\Pi_n^\perp$ is an orthogonal
projection, so $\C_M$ is self-adjoint and \eqref{eq:C-form} holds.
In particular, $\C_MH=0$ if and only if $\Sop H$ is a multiple of
$n$, i.e., if and only if $H$ is a multiple of~$M$.

(ii) Note that
$\det(a\odot\xi)=-\tfrac14(a_1\xi_2-a_2\xi_1)^2\le0$.
Let $\det M>0$ and $|a|=|\xi|=1$. Then
$a\odot\xi\ne0$, and $a\odot\xi$ is not a multiple of $M$,
since $\det(cM)=c^2\det M>0$ for $c\ne0$. By (i), the left-hand
side of \eqref{eq:LH} is then positive. It is continuous on the
compact set $\{|a|=|\xi|=1\}$ and thus has a positive minimum $c$
there, and \eqref{eq:LH} follows by homogeneity.

Conversely, let $\det M\le0$. We write
$M=R\operatorname{diag}(\mu,-\nu)R^{\mathsf T}$ with a rotation
$R$ and $\mu,\nu\ge0$, not both zero. For
$a_0=(\sqrt\mu,\sqrt\nu)$ and $\xi_0=(\sqrt\mu,-\sqrt\nu)$, we have
$a_0\odot\xi_0=\operatorname{diag}(\mu,-\nu)$, and thus
$M=a\odot\xi$ with $a=Ra_0\ne0$ and $\xi=R\xi_0\ne0$. For this
pair, $\C_M(a\odot\xi)=\C_MM=0$.
\end{proof}

In particular, the operator $u\mapsto\Div\sigma(\DD u)$ is strongly
elliptic at a point if and only if $\det\DD u>0$ there.

\begin{rem}\label{rem:torus}
There is no $u\in C^1(\TT^2)$ with $\det\DD u>0$ everywhere. Indeed,
$\DD u$ would then be definite at every point, and the continuous
function $\Div u=\tr\DD u$ would have no zero and hence a fixed sign
on the connected torus, which contradicts
$\int_{\TT^2}\Div u\dx=0$. By Lemma~\ref{lem:derivative}\,(ii), the
operator $u\mapsto\Div\sigma(\DD u)$ thus fails to be strongly
elliptic at some point for every periodic velocity field, and
equation \eqref{eq:main} is never uniformly parabolic on~$\TT^2$.
It may even fail to be strongly elliptic at every point. For
$u_*(x_1,x_2)=(\sin x_1,\cos x_1)$, we have
\[
 \DD u_*=
 \begin{pmatrix}
  \cos x_1&-\frac12\sin x_1\\[2pt]
  -\frac12\sin x_1&0
 \end{pmatrix},\qquad
 d(\DD u_*)^2=\cos^2x_1+e^{-2},
 \qquad\text{and}\qquad
 \det\DD u_*=-\tfrac14\sin^2x_1 .
\]
Thus, $u_*$ satisfies the assumption of Theorem~\ref{thm:main}, since
$d(\DD u_*)\ge e^{-1}$, but the operator is strongly elliptic at no
point of~$\TT^2$ when $u=u_*$, since $\det\DD u_*\le0$.
\end{rem}

\subsection{Calculus inequalities}

We recall the product and composition estimates of Moser type that
are used in Sections~\ref{sec:apriori}--\ref{sec:proofs}. These
estimates are classical; see, e.g.,
\cite{KatoPonce1988,KlainermanMajda1981,Moser1966},
\cite[Proposition~2.1]{Majda1984}, and
\cite[Chapter~13, Section~3]{Taylor2011}.

\begin{lem}\label{lem:product}
Let $j\ge0$ be an integer.
\begin{enumerate}[\upshape (i)]
\item For $f,g\in H^j\cap L^\infty$,
\begin{equation}\label{eq:prod-tame}
 \|fg\|_{H^j}\le C_j\bigl(\|f\|_{L^\infty}\|g\|_{H^j}
  +\|g\|_{L^\infty}\|f\|_{H^j}\bigr).
\end{equation}
\item Let $j\ge2$, and let $\mu,\nu$ be multiindices with
$|\mu|\ge1$, $|\nu|\ge1$, and $|\mu|+|\nu|=j$. For
$f,g\in H^{j-1}\cap W^{1,\infty}$,
\begin{equation}\label{eq:prod-interior}
 \|\partial^\mu f\,\partial^\nu g\|_{L^2}
 \le C_j\bigl(\|\nabla f\|_{L^\infty}\|g\|_{H^{j-1}}
  +\|\nabla g\|_{L^\infty}\|f\|_{H^{j-1}}\bigr).
\end{equation}
\item Let $F:\R^p\to\R^q$ be smooth, and let $\Lambda>0$. For every
$\R^p$-valued $v\in H^j\cap L^\infty$ with
$\|v\|_{L^\infty}\le\Lambda$,
\begin{equation}\label{eq:moser}
 \|F(v)\|_{H^j}\le C(j,F,\Lambda)\bigl(1+\|v\|_{H^j}\bigr).
\end{equation}
\end{enumerate}
The estimates in (i) and (ii) also hold for products and contractions
of vector- and matrix-valued functions.
\end{lem}

Part (ii) is obtained from the inequality
\[
 \|\partial^\beta f\,\partial^\gamma g\|_{L^2}
 \le C_m\bigl(\|f\|_{L^\infty}\|g\|_{H^m}
  +\|g\|_{L^\infty}\|f\|_{H^m}\bigr),
 \qquad|\beta|+|\gamma|=m,
\]
applied with $m=j-2$ and with first-order derivatives of $f$ and $g$
in place of $f$ and~$g$. This inequality, on which the proof of (i) is
based, follows from the Gagliardo-Nirenberg
inequality~\cite{Nirenberg1959} and H\"older's inequality.

By (i) and the Sobolev embedding, we have
$\|fg\|_{H^j}\le C_j\|f\|_{H^j}\|g\|_{H^j}$ for every integer
$j\ge2$; we refer to this as the algebra property of~$H^j$. We also
recall the inequality
\begin{equation}\label{eq:agmon}
 \|f\|_{L^\infty}\le C\|f\|_{L^2}^{1/2}\|f\|_{H^2}^{1/2},
 \qquad f\in H^2,
\end{equation}
which is another special case of the Gagliardo-Nirenberg inequality.

We also use the Fourier truncations
\begin{equation}\label{eq:JN}
 P_Nf(x)=\sum_{\xi\in\ZZ^2,\ |\xi|\le N}\hat f(\xi)\exp(i\xi\cdot x),
 \qquad N\in\{1,2,\ldots\},
\end{equation}
where $\hat f(\xi)$, $\xi\in\ZZ^2$, are the Fourier coefficients
of~$f$. They are applied componentwise to vector fields, and we denote
by $V_N$ the space of all $\R^2$-valued trigonometric polynomials $v$
with $P_Nv=v$. The operator $P_N$ maps real-valued functions to
real-valued functions, is self-adjoint on $L^2$, and commutes
with derivatives. For every integer
$k\ge0$ and every $f\in H^k$, we have
$\|P_Nf\|_{H^k}\le\|f\|_{H^k}$, and $P_Nf\to f$ in $H^k$ as
$N\to\infty$. Moreover, for all integers $k\ge0$ and $N\ge1$,
\begin{align}
 \|(I-P_N)f\|_{H^k}&\le\frac{\sqrt2}{N}\|(I-P_N)f\|_{H^{k+1}},
   \label{eq:trunc-down}\\
 \|(I-P_N)f\|_{W^{1,\infty}}&\le C_kN^{2-k}\|f\|_{H^k}
   \qquad\text{if }k\ge3. \label{eq:trunc-sup}
\end{align}
These estimates follow from Parseval's identity and, in the case of
\eqref{eq:trunc-sup}, the Cauchy-Schwarz inequality.

\subsection{The magnitude and the direction of the strain rate}

Recall the notation \eqref{eq:Qrn}. The next lemma provides pointwise
and Sobolev bounds for $r$ and $n$ when the strain rate is bounded
away from zero.

\begin{lem}\label{lem:rn}
Let $\delta>0$ and $\Lambda>0$, and let $u\in W^{2,\infty}$
satisfy
\begin{equation}\label{eq:hyp}
 r\ge\delta\quad\text{on }\TT^2\qquad\text{and}\qquad\|u\|_{W^{2,\infty}}\le\Lambda .
\end{equation}
Then
\begin{equation}\label{eq:rn-pointwise}
 \|\nabla r\|_{L^\infty}\le C\Lambda\qquad\text{and}\qquad
 \|\nabla n\|_{L^\infty}\le C\delta^{-1}\Lambda .
\end{equation}
If, in addition, $u\in H^{j+1}$ for an integer $j\ge0$,
then
\begin{equation}\label{eq:rn-sobolev}
 \|r\|_{H^j}+\|n\|_{H^j}
 \le C(j,e,\delta,\Lambda)\bigl(1+\|u\|_{H^{j+1}}\bigr).
\end{equation}
\end{lem}

\begin{proof}
Since $|\Sop M|\le\sqrt2|M|$, we have $|Q|\le\sqrt2|\nabla u|$ and
$|\partial_iQ|\le\sqrt2|\nabla\partial_iu|$, so that
$\|Q\|_{L^\infty}+\|\nabla Q\|_{L^\infty}\le C\Lambda$. Differentiating
$r^2=Q:Q$ and $n=Q/r$, we get
\begin{equation}\label{eq:d-rn}
 \partial_ir=n:\partial_iQ\qquad\text{and}\qquad
 \partial_in=\frac1r\,\Pi_n^\perp\partial_iQ,\qquad i=1,2,
\end{equation}
and \eqref{eq:rn-pointwise} follows because $|n|=1$ and $r\ge\delta$.
Since $|Q|\ge\delta$, we have $r=F_1(Q)$ and $n=F_2(Q)$ for smooth
maps $F_1$ and $F_2$ on $\Sym\cong\R^3$ that coincide with
$Q\mapsto|Q|$ and $Q\mapsto Q/|Q|$ on $\{|Q|\ge\delta\}$. Thus,
\eqref{eq:rn-sobolev} follows from \eqref{eq:moser} and
$\|Q\|_{H^j}\le2\|u\|_{H^{j+1}}$.
\end{proof}

Next, we estimate the differences of the magnitudes and of the
directions that correspond to two velocity fields.

\begin{lem}\label{lem:differences}
Let $j\ge2$ be an integer, let $\delta>0$ and $R>0$, and let
$u_1,u_2\in H^{j+1}$ satisfy
\begin{equation}\label{eq:hyp-pair}
 r_i:=r[u_i]\ge\delta\quad\text{on }\TT^2\qquad\text{and}\qquad
 \|u_i\|_{H^{j+1}}\le R,\qquad i=1,2 .
\end{equation}
Let $Q_i=Q[u_i]$, $n_i=n[u_i]$, and
\begin{equation}\label{eq:wzV}
 w=u_1-u_2,\qquad z=r_1-r_2,\qquad\text{and}\qquad V=n_1-n_2 .
\end{equation}
Then
\begin{equation}\label{eq:diff-high}
 \|z\|_{H^j}+\|V\|_{H^j}\le C(j,e,\delta,R)\,\|w\|_{H^{j+1}} .
\end{equation}
\end{lem}

\begin{proof}
In this proof, $C$ denotes a constant that depends only on
$j,e,\delta$, and~$R$. Since
$\|Q_i\|_{H^j}\le2\|u_i\|_{H^{j+1}}\le2R$ and $j\ge2$, the Sobolev
embedding gives $\|Q_i\|_{L^\infty}\le C$.
As in the proof of Lemma~\ref{lem:rn}, the estimate \eqref{eq:moser},
applied to smooth functions that coincide with $Q\mapsto|Q|$ and
$Q\mapsto Q/|Q|$ on $\{|Q|\ge\delta\}$ and with $t\mapsto1/t$ on
$\{t\ge\delta\}$, gives
\[
 \|r_i\|_{H^j}+\|n_i\|_{H^j}+\|r_1^{-1}\|_{H^j}
 +\|(r_1+r_2)^{-1}\|_{H^j}\le C,\qquad i=1,2 .
\]
Let
\[
 a=\frac{Q_1+Q_2}{r_1+r_2}=\frac{r_1n_1+r_2n_2}{r_1+r_2}.
\]
Since $r_1^2-r_2^2=(Q_1+Q_2):(Q_1-Q_2)$ and
$n_1-n_2=r_1^{-1}(Q_1-Q_2)-r_1^{-1}(r_1-r_2)\,n_2$, we have the
identities
\begin{equation}\label{eq:diff-id}
 z=a:(Q_1-Q_2),\qquad
 V=\frac1{r_1}\bigl((Q_1-Q_2)-z\,n_2\bigr),\qquad\text{and}\qquad
 Q_1-Q_2=\Sop\,\DD w .
\end{equation}
Since $H^j$ is an algebra, we have $\|a\|_{H^j}\le C$, and the first
identity in \eqref{eq:diff-id} gives
\[
 \|z\|_{H^j}\le C\|Q_1-Q_2\|_{H^j}\le C\|w\|_{H^{j+1}} .
\]
In the same way, the second identity in \eqref{eq:diff-id} gives
\[
 \|V\|_{H^j}\le C\bigl(\|Q_1-Q_2\|_{H^j}+\|z\|_{H^j}\bigr)
 \le C\|w\|_{H^{j+1}},
\]
which is \eqref{eq:diff-high}.
\end{proof}

\section{A priori estimates}
\label{sec:apriori}

In this section, we establish the main a priori estimate used in the proofs of the main results. We formulate it
simultaneously for equation \eqref{eq:main-n} and for its Galerkin
approximations, to which it is applied in
Sections~\ref{sec:existence} and~\ref{sec:proofs}. Recall the
truncations $P_N$ from \eqref{eq:JN}, and set $P_\infty=I$. For $N\in\{1,2,\ldots\}\cup\{\infty\}$, we
consider
\begin{equation}\label{eq:galerkin}
 \partial_tu+P_N(u\cdot\nabla u)=\kappa\,P_N\Div(\Sop n)
 \qquad\text{and}\qquad P_Nu=u ,
\end{equation}
where $n=n[u]=\Sop\,\DD u/|\Sop\,\DD u|$.
For $N=\infty$ this is \eqref{eq:main-n}. By a \emph{smooth
solution} of \eqref{eq:galerkin} on an interval $\mathcal I$ we
mean a function $u\in C^\infty(\mathcal I\times\TT^2)$ with
$r[u]>0$ on $\mathcal I\times\TT^2$ that satisfies
\eqref{eq:galerkin}.

The following coercivity lemma is the main step in the proof of the
energy estimate. It shows that the stress term in the energy balance
controls the direction $n$ in~$H^k$.

\begin{lem}\label{lem:coercivity}
Let $\delta>0$, $\Lambda>0$, and let $u\in C^\infty(\TT^2)$
satisfy \eqref{eq:hyp}. Then, for every integer $k\ge0$,
\begin{equation}\label{eq:coercivity}
 \sum_{|\alpha|\le k}\int_{\TT^2}
   \partial^\alpha Q:\partial^\alpha n\dx
 \ge\frac\delta2\|n\|_{H^k}^2
   -C(k,e,\delta,\Lambda)\bigl(1+\|u\|_{H^k}^2\bigr).
\end{equation}
\end{lem}

Note that the left-hand side of \eqref{eq:coercivity}
involves
$k+1$ derivatives of $u$, whereas only $\|u\|_{H^k}$ appears
on the right-hand side, and that the constant depends on $u$ only
through $\delta$ and~$\Lambda$.

\begin{proof}
For $\alpha=0$ we have $Q:n=r$ and $|n|=1$, and hence
\begin{equation}\label{eq:coer-zero}
 \int_{\TT^2}Q:n\dx=\int_{\TT^2}r\dx\ge\delta\|n\|_{L^2}^2 .
\end{equation}
Next, let $1\le|\alpha|=j\le k$. By the Leibniz rule applied to
$Q=rn$, we have
\begin{equation}\label{eq:coer-leibniz}
 \partial^\alpha Q=r\,\partial^\alpha n+(\partial^\alpha r)\,n
 +\cR_\alpha,\qquad\text{where}\qquad
 \cR_\alpha=\sum_{0<\beta<\alpha}\binom\alpha\beta
   \partial^\beta r\,\partial^{\alpha-\beta}n ,
\end{equation}
and therefore
\begin{equation}\label{eq:coer-split}
 \int_{\TT^2}\partial^\alpha Q:\partial^\alpha n\dx
 =\int_{\TT^2}r|\partial^\alpha n|^2\dx
 +\int_{\TT^2}\partial^\alpha r\,(n:\partial^\alpha n)\dx
 +\int_{\TT^2}\cR_\alpha:\partial^\alpha n\dx
 =:I_1+I_2+I_3 .
\end{equation}

For the first term, since $r\ge\delta$, we have
$I_1\ge\delta\|\partial^\alpha n\|_{L^2}^2$. Next, we treat~$I_3$.
If $j=1$, then $\cR_\alpha=0$. If $j\ge2$, each term of $\cR_\alpha$
is a product of a derivative of $r$ and a derivative of $n$, both of
order at least one, of total order~$j$. By \eqref{eq:prod-interior},
\eqref{eq:rn-pointwise}, and \eqref{eq:rn-sobolev}, we get
\[
 \|\cR_\alpha\|_{L^2}
 \le C\bigl(\|\nabla r\|_{L^\infty}\|n\|_{H^{j-1}}
   +\|\nabla n\|_{L^\infty}\|r\|_{H^{j-1}}\bigr)
 \le C(k,e,\delta,\Lambda)\bigl(1+\|u\|_{H^j}\bigr),
\]
which implies
$|I_3|\le C(k,e,\delta,\Lambda)(1+\|u\|_{H^k})\|n\|_{H^k}$.

It remains to estimate~$I_2$. This is the main term, since
$\partial^\alpha r$ contains $j+1$ derivatives of $u$ and
cannot be bounded by $\|u\|_{H^k}$ when $j=k$. We use the
constraint $|n|^2=1$. Applying $\partial^\alpha$ to it and
using the Leibniz rule, we obtain
\begin{equation}\label{eq:unit}
 n:\partial^\alpha n=G_\alpha,\qquad\text{where}\qquad
 G_\alpha=-\frac12\sum_{0<\beta<\alpha}\binom\alpha\beta
   \partial^\beta n:\partial^{\alpha-\beta}n .
\end{equation}
Thus, the component of $\partial^\alpha n$ in the direction of $n$
is a sum of products of derivatives of $n$ of order at most~$j-1$. If $j=1$, then $G_\alpha=0$ and $I_2=0$. For $j\ge2$, we
choose $\ell\in\{1,2\}$ with $\alpha_\ell\ge1$ and write
$\partial^\alpha=\partial_\ell\partial^{\alpha'}$, where
$|\alpha'|=j-1$. Integrating by parts on the torus, we get
\begin{equation}\label{eq:coer-ibp}
 I_2=\int_{\TT^2}\partial_\ell\partial^{\alpha'}r\;G_\alpha\dx
 =-\int_{\TT^2}\partial^{\alpha'}r\;\partial_\ell G_\alpha\dx .
\end{equation}
Each term of $\partial_\ell G_\alpha$ is a product of two
derivatives of $n$, both of order at least one, of total
order~$j+1$. Hence, by \eqref{eq:prod-interior} with $j+1$ in place
of~$j$,
\[
 \|\partial_\ell G_\alpha\|_{L^2}
 \le C\|\nabla n\|_{L^\infty}\|n\|_{H^j}.
\]
Only $j-1$ derivatives of $r$ are left in \eqref{eq:coer-ibp}, and
\eqref{eq:rn-pointwise} and \eqref{eq:rn-sobolev} give
\[
 |I_2|\le C\|r\|_{H^{j-1}}\|\nabla n\|_{L^\infty}
   \|n\|_{H^j}
 \le C(k,e,\delta,\Lambda)\bigl(1+\|u\|_{H^k}\bigr)\|n\|_{H^k}.
\]

Finally, summing \eqref{eq:coer-split} over $1\le|\alpha|\le k$ and
adding \eqref{eq:coer-zero}, we arrive at
\[
 \sum_{|\alpha|\le k}\int_{\TT^2}
   \partial^\alpha Q:\partial^\alpha n\dx
 \ge\delta\|n\|_{H^k}^2
   -C_1\bigl(1+\|u\|_{H^k}\bigr)\|n\|_{H^k}
\]
with $C_1=C_1(k,e,\delta,\Lambda)$. Thanks to Young's inequality, the
last term is bounded by
$\frac\delta2\|n\|_{H^k}^2+\delta^{-1}C_1^2(1+\|u\|_{H^k}^2)$,
and \eqref{eq:coercivity} follows.
\end{proof}

The energy estimate for \eqref{eq:galerkin} reads as follows.

\begin{prop}\label{prop:energy}
Let $N\in\{1,2,\ldots\}\cup\{\infty\}$, let $\delta,\Lambda>0$,
and let $u$ be a smooth solution of \eqref{eq:galerkin} on an
interval $\mathcal I$ such that $u(t)$ satisfies \eqref{eq:hyp}
for every $t\in\mathcal I$. Then, for every integer $k\ge0$ and
all $t\in\mathcal I$,
\begin{equation}\label{eq:energy}
 \ddt\|u\|_{H^k}^2+\kappa\delta\|n\|_{H^k}^2
 \le C(k,e,\kappa,\delta,\Lambda)\bigl(1+\|u\|_{H^k}^2\bigr).
\end{equation}
The constant does not depend on~$N$.
\end{prop}

\begin{proof}
Let $|\alpha|\le k$. We apply $\partial^\alpha$ to
\eqref{eq:galerkin} and take the $L^2$ inner product with
$\partial^\alpha u$. Since $P_N$ is self-adjoint and commutes with
$\partial^\alpha$, and since
$P_N\partial^\alpha u=\partial^\alpha u$, the projection drops out
of both nonlinear terms, and
\begin{equation}\label{eq:en-id}
 \frac12\ddt\|\partial^\alpha u\|_{L^2}^2
 =-\langle \partial^\alpha(u\cdot\nabla u),\partial^\alpha u\rangle
  +\kappa\langle \Div(\Sop\partial^\alpha n),\partial^\alpha u\rangle.
\end{equation}

\emph{The stress term.} We integrate by parts. Since the matrix
$\Sop\partial^\alpha n$ is symmetric and $\Sop$ is self-adjoint with
respect to the Frobenius inner product, we have
\begin{equation}\label{eq:en-stress}
 \langle \Div(\Sop\partial^\alpha n),\partial^\alpha u\rangle
 =-\int_{\TT^2}\Sop\partial^\alpha n:\DD\partial^\alpha u\dx
 =-\int_{\TT^2}\partial^\alpha n:\partial^\alpha Q\dx .
\end{equation}

\emph{The advective term.} We write
\[
 \partial^\alpha(u\cdot\nabla u)
 =u\cdot\nabla\partial^\alpha u
 +\sum_{0<\beta\le\alpha}\binom\alpha\beta
   \partial^\beta u\cdot\nabla\partial^{\alpha-\beta}u .
\]
An integration by parts gives
$\langle u\cdot\nabla\partial^\alpha u,\partial^\alpha u\rangle
=-\frac12\int_{\TT^2}(\Div u)|\partial^\alpha u|^2\dx$, and the
absolute value of this expression is at most
$\|\nabla u\|_{L^\infty}\|\partial^\alpha u\|_{L^2}^2$. Each term of
the sum is a product
of two derivatives of $u$, each of order at least one, of total
order~$|\alpha|+1$. If $|\alpha|\ge1$, \eqref{eq:prod-interior}
bounds its $L^2$ norm by
$C\|\nabla u\|_{L^\infty}\|u\|_{H^{|\alpha|}}$; if
$\alpha=0$, the sum is empty. Hence,
\begin{equation}\label{eq:en-adv}
 \Bigl|\sum_{|\alpha|\le k}
  \langle \partial^\alpha(u\cdot\nabla u),\partial^\alpha u\rangle\Bigr|
 \le C_k\|\nabla u\|_{L^\infty}\|u\|_{H^k}^2
 \le C_k\Lambda\|u\|_{H^k}^2 .
\end{equation}

Summing \eqref{eq:en-id} over $|\alpha|\le k$ and using
\eqref{eq:en-stress}, \eqref{eq:en-adv}, and
Lemma~\ref{lem:coercivity}, we arrive at
\[
 \frac12\ddt\|u\|_{H^k}^2+\frac{\kappa\delta}{2}\|n\|_{H^k}^2
 \le C_k\Lambda\|u\|_{H^k}^2
 +\kappa\,C(k,e,\delta,\Lambda)\bigl(1+\|u\|_{H^k}^2\bigr),
\]
which is \eqref{eq:energy}.
\end{proof}

\section{Existence of solutions}
\label{sec:existence}

Here we construct solutions of \eqref{eq:main} by the Galerkin
method. The time interval on which they exist depends only on the
$H^s$ norm of the data and on the lower bound for the strain rate.
We fix an integer $s\ge4$ and numbers $M>0$ and $d_*>0$, and we set
\begin{equation}\label{eq:R-delta}
 R=2(1+M)\qquad\text{and}\qquad\delta=\tfrac12d_* .
\end{equation}
As initial data for the Galerkin system, we take the Fourier
truncations of the given data. The following lemma shows that the
truncations $P_K\phi$ of $\phi\in\B_s(M,d_*)$ belong to
$\B_s(M,\frac34d_*)$ if $K$ is large.

\begin{lem}\label{lem:trunc-gap}
There is $N_0=N_0(s,M,d_*)$ such that
$P_K\phi\in\B_s(M,\frac34d_*)$ for all $\phi\in\B_s(M,d_*)$ and
all $K\ge N_0$.
\end{lem}

\begin{proof}
We have $\|P_K\phi\|_{H^s}\le\|\phi\|_{H^s}\le M$. By
\eqref{eq:d-lip} and \eqref{eq:trunc-sup},
\[
 |d(\DD P_K\phi)-d(\DD\phi)|
 \le\sqrt2|\DD(I-P_K)\phi|
 \le2\|(I-P_K)\phi\|_{W^{1,\infty}}\le C_sK^{2-s}M
\]
pointwise on $\TT^2$, and the right-hand side is at most
$\frac14d_*$ if $K$ is sufficiently large.
\end{proof}

Next, we solve the Galerkin system \eqref{eq:galerkin} on a time
interval that does not depend on the truncation parameter~$N$.

\begin{prop}\label{prop:galerkin}
There exist $T>0$ and $C_0>0$, depending only on
$s,e,\kappa,M,d_*$, and for every integer $k\ge s$ a constant
$C_k$, depending only on $k,s,e,\kappa,M,d_*$, with the
following property. Let $u_0\in\B_s(M,d_*)$, let $N\ge N_0$ be an
integer, where $N_0$ is the number of Lemma~\ref{lem:trunc-gap}, and
let $\psi=P_Nu_0$. Then \eqref{eq:galerkin} has a unique smooth
solution $u_N$ on $[0,T]$ with $u_N(0)=\psi$, and, with
$r_N=r[u_N]$ and $n_N=n[u_N]$,
\begin{align}
 &\sup_{0\le t\le T}\|u_N(t)\|_{H^s}\le R,\qquad
 \min_{[0,T]\times\TT^2}r_N\ge\tfrac58d_*,\qquad\text{and}\qquad
 \int_0^T\|n_N(t)\|_{H^s}^2\dt\le C_0, \label{eq:gal-bounds}\\
 &\sup_{0\le t\le T}\|u_N(t)\|_{H^k}^2
 +\int_0^T\|n_N(t)\|_{H^k}^2\dt
 \le C_k\bigl(1+\|\psi\|_{H^k}^2\bigr)
 \qquad\text{for all }k\ge s. \label{eq:gal-high}
\end{align}
\end{prop}

\begin{proof}
By Lemma~\ref{lem:trunc-gap}, $\psi\in V_N\cap\B_s(M,\frac34d_*)$.
We first solve \eqref{eq:galerkin} locally in time. The space $V_N$
is finite-dimensional, and
$\mathcal O_N=\{v\in V_N:\min_{\TT^2}d(\DD v)>0\}$ is an open subset
of~$V_N$. Since $Q\mapsto Q/|Q|$ is smooth on $\Sym\setminus\{0\}$,
the map
\[
 v\longmapsto-P_N(v\cdot\nabla v)+\kappa\,P_N\Div(\Sop n[v])
\]
is smooth from $\mathcal O_N$ to~$V_N$. As $\psi\in\mathcal O_N$,
the theory of ordinary differential equations gives a unique maximal
solution $u_N\in C^\infty([0,T_N^{\max});\mathcal O_N)$ of
\eqref{eq:galerkin} with $u_N(0)=\psi$, and if $T_N^{\max}<\infty$,
then $u_N(t)$ leaves every compact subset of $\mathcal O_N$ as
$t\to T_N^{\max}$. As a function of $(t,x)$, $u_N$ is smooth.

Next, we show that the solution exists on an interval $[0,T]$ that
does not depend on $N$, and that \eqref{eq:gal-bounds} holds. Let
$T_N$ be the supremum of all $t\in[0,T_N^{\max})$ such that
\begin{equation}\label{eq:bootstrap}
 \|u_N(\tau)\|_{H^s}<R\quad\text{and}\quad
 \min_{\TT^2}r_N(\tau)>\delta\qquad\text{for all }\tau\in[0,t].
\end{equation}
Since $\|\psi\|_{H^s}\le M<R$ and
$\min_{\TT^2}r_N(0)\ge\frac34d_*>\delta$, we have $T_N>0$ by
continuity. By the Sobolev embedding, there is a constant
$C_{\mathrm S}$ such that
$\|v\|_{W^{2,\infty}}\le C_{\mathrm S}\|v\|_{H^s}$, so that $u_N$
satisfies \eqref{eq:hyp} on $[0,T_N)$ with $\Lambda=C_{\mathrm S}R$.
Hence, Proposition~\ref{prop:energy} with $k=s$ gives
\begin{equation}\label{eq:gal-Hs}
 \ddt\|u_N\|_{H^s}^2+\kappa\delta\|n_N\|_{H^s}^2
 \le C_1\bigl(1+\|u_N\|_{H^s}^2\bigr)\le C_1(1+R^2)
 \qquad\text{on }[0,T_N),
\end{equation}
where $C_1$ depends only on $s,e,\kappa,M,d_*$. Moreover, by
\eqref{eq:galerkin} and the algebra property of $H^{s-1}$,
\begin{equation}\label{eq:gal-dt}
 \|\partial_tu_N\|_{H^{s-1}}
 \le C_2R^2+2\kappa\|\Sop n_N\|_{H^s}
 \le C_2R^2+3\kappa\|n_N\|_{H^s}\qquad\text{on }[0,T_N),
\end{equation}
and by \eqref{eq:d-lip} and the Sobolev embedding (recall that
$s-1\ge3$),
\begin{equation}\label{eq:gal-r}
 \|r_N(t)-r_N(0)\|_{L^\infty}
 \le\sqrt2\|\DD(u_N(t)-\psi)\|_{L^\infty}
 \le C_3\|u_N(t)-\psi\|_{H^{s-1}}.
\end{equation}

We now fix $T>0$, depending only on $s,e,\kappa,M,d_*$, such that
\begin{equation}\label{eq:T-cond}
 C_1(1+R^2)\,T\le1\qquad\text{and}\qquad
 C_3\Bigl(C_2R^2\,T
  +3\Bigl(\frac{\kappa(M^2+1)\,T}{\delta}\Bigr)^{1/2}\Bigr)
 \le\tfrac18d_* ,
\end{equation}
and we let $0\le t<\min\{T_N,T\}$. Integrating \eqref{eq:gal-Hs} in
time and using $\|\psi\|_{H^s}\le M$ and the first condition in
\eqref{eq:T-cond}, we obtain
\begin{equation}\label{eq:gal-improved-1}
 \|u_N(t)\|_{H^s}\le(M^2+1)^{1/2}\le\tfrac12R\qquad\text{and}\qquad
 \int_0^t\|n_N\|_{H^s}^2\dtau\le\frac{M^2+1}{\kappa\delta}.
\end{equation}
Integrating \eqref{eq:gal-dt} in time and using the Cauchy-Schwarz
inequality and \eqref{eq:gal-improved-1}, we get
\[
 \|u_N(t)-\psi\|_{H^{s-1}}
 \le C_2R^2\,t+3\kappa\sqrt t
   \Bigl(\int_0^t\|n_N\|_{H^s}^2\dtau\Bigr)^{1/2}
 \le C_2R^2\,t+3\Bigl(\frac{\kappa(M^2+1)\,t}{\delta}\Bigr)^{1/2},
\]
so that, by \eqref{eq:gal-r} and the second condition in
\eqref{eq:T-cond},
\begin{equation}\label{eq:gal-improved-2}
 \min_{\TT^2}r_N(t)\ge\tfrac34d_*-\tfrac18d_*=\tfrac58d_* .
\end{equation}
We claim that $T_N>T$. Suppose that $T_N\le T$. If
$T_N<T_N^{\max}$, then the bounds \eqref{eq:gal-improved-1} and
\eqref{eq:gal-improved-2} hold at $t=T_N$ by continuity, so that
\eqref{eq:bootstrap} holds on a slightly larger interval,
contradicting the definition of~$T_N$. If $T_N=T_N^{\max}$, then by
\eqref{eq:gal-improved-1} and \eqref{eq:gal-improved-2} the solution
stays in the compact subset
$\{v\in V_N:\|v\|_{H^s}\le\frac12R,\
\min_{\TT^2}d(\DD v)\ge\frac58d_*\}$ of $\mathcal O_N$ on
$[0,T_N^{\max})$, which is impossible. Hence, the solution exists on
$[0,T]$, and \eqref{eq:gal-bounds} holds with
$C_0=(M^2+1)/(\kappa\delta)$.

It remains to prove \eqref{eq:gal-high}. Let $k\ge s$ and
$y=\|u_N\|_{H^k}^2$. Since $u_N$ satisfies \eqref{eq:hyp} on $[0,T]$
with the same $\delta$ and $\Lambda$, Proposition~\ref{prop:energy}
gives $\ddt y+\kappa\delta\|n_N\|_{H^k}^2\le C_k'(1+y)$, where
$C_k'$ depends only on $k,s,e,\kappa,M,d_*$. Then
$1+y(t)\le(1+y(0))\exp(C_k't)$ by Gr\"onwall's inequality, and
integrating the differential inequality once more, we get
\[
 \kappa\delta\int_0^T\|n_N\|_{H^k}^2\dt
 \le y(0)+C_k'\int_0^T(1+y)\dt
 \le\bigl(1+\|\psi\|_{H^k}^2\bigr)\exp(C_k'T).
\]
This proves \eqref{eq:gal-high}.
\end{proof}

We now let $N\to\infty$ in the Galerkin approximations of
Proposition~\ref{prop:galerkin} to obtain a solution
of~\eqref{eq:main}.

\begin{prop}\label{prop:existence}
Let $T$, $C_0$, and $C_k$ be as in
Proposition~\ref{prop:galerkin}, and let $u_0\in\B_s(M,d_*)$. Then
\eqref{eq:main} has a solution
$u\in L^\infty(0,T;H^s)\cap C([0,T];H^{s-1})$ on $[0,T]$ with
$u(0)=u_0$ such that, with $r=r[u]$ and $n=n[u]$,
\begin{equation}\label{eq:sm-bounds}
 \sup_{0\le t\le T}\|u(t)\|_{H^s}\le R,\qquad
 \min_{[0,T]\times\TT^2}r\ge\tfrac58d_*,\qquad\text{and}\qquad
 \int_0^T\|n(t)\|_{H^s}^2\dt\le C_0 .
\end{equation}
This solution is the limit in $C([0,T];H^{s-1})$ of a subsequence of
the solutions $u_N$ of Proposition~\ref{prop:galerkin}. If, in
addition, $u_0\in H^k$ for an integer $k>s$, then
$u\in L^\infty(0,T;H^k)\cap C([0,T];H^{k-1})$,
$n\in L^2(0,T;H^k)$, and
\begin{equation}\label{eq:sm-high}
 \sup_{0\le t\le T}\|u(t)\|_{H^k}^2
 +\int_0^T\|n(t)\|_{H^k}^2\dt
 \le C_k\bigl(1+\|u_0\|_{H^k}^2\bigr).
\end{equation}
\end{prop}

\begin{proof}
For $N\ge N_0$ let $u_N$ be the solution of \eqref{eq:galerkin} given
by Proposition~\ref{prop:galerkin}. By \eqref{eq:gal-bounds}, the
sequence $(u_N)$ is bounded in $C([0,T];H^s)$ and $(n_N)$ is bounded
in $L^2(0,T;H^s)$. By \eqref{eq:galerkin} and the algebra property of
$H^{s-1}$,
\[
 \|\partial_tu_N\|_{H^{s-1}}
 \le C\|u_N\|_{H^s}^2+3\kappa\|n_N\|_{H^s},
\]
so that $(\partial_tu_N)$ is bounded in $L^2(0,T;H^{s-1})$ and
\[
 \|u_N(t)-u_N(t')\|_{H^{s-1}}
 \le|t-t'|^{1/2}\|\partial_tu_N\|_{L^2(0,T;H^{s-1})}
 \le C|t-t'|^{1/2}
\]
uniformly in~$N$. Since the embedding
$H^s\hookrightarrow H^{s-1}$ is compact, the Arzel\`a-Ascoli
theorem gives a subsequence, still denoted by $(u_N)$, and a
function $u$ such that
\begin{equation}\label{eq:sm-conv}
 u_N\to u\quad\text{in }C([0,T];H^{s-1}).
\end{equation}
For every $t\in[0,T]$, the sequence $(u_N(t))$ is bounded in $H^s$
and converges to $u(t)$ in~$H^{s-1}$. Hence, $u(t)\in H^s$,
$u_N(t)\to u(t)$ weakly in $H^s$, and $\|u(t)\|_{H^s}\le R$ by
\eqref{eq:gal-bounds}. In particular, $u\in L^\infty(0,T;H^s)$.

Since $s-2\ge2$, \eqref{eq:sm-conv} and the Sobolev embedding imply
that $Q_N=\Sop\,\DD u_N\to Q=\Sop\,\DD u$ uniformly on
$[0,T]\times\TT^2$, so that $r=|Q|\ge\frac58d_*$ by
\eqref{eq:gal-bounds}. By Lemma~\ref{lem:differences} with $j=s-2$,
$\|n_N-n\|_{H^{s-2}}\le C\|u_N-u\|_{H^{s-1}}$ with a constant
independent of $N$, hence $n_N\to n=n[u]$ in $C([0,T];H^{s-2})$.
Since $(n_N)$ is bounded in $L^2(0,T;H^s)$, a further subsequence
converges weakly in this space. The weak limit is $n$, and thus
$\int_0^T\|n\|_{H^s}^2\dt\le C_0$, which proves \eqref{eq:sm-bounds}.

Next, we pass to the limit in the integrated form of
\eqref{eq:galerkin},
\[
 u_N(t)=P_Nu_0+\int_0^t\bigl(-P_N(u_N\cdot\nabla u_N)
   +\kappa\,P_N\Div(\Sop n_N)\bigr)\dtau .
\]
By \eqref{eq:sm-conv} and the algebra property of $H^{s-2}$, we have
$u_N\cdot\nabla u_N\to u\cdot\nabla u$ in $C([0,T];H^{s-2})$. Also,
$\Div(\Sop n_N)\to\Div(\Sop n)$ in $C([0,T];H^{s-3})$, since
$n_N\to n$ in $C([0,T];H^{s-2})$. Moreover, if
$f_N\to f$ in $C([0,T];H^j)$ and $f$ is bounded in $H^{j+1}$ on
$[0,T]$, then \eqref{eq:trunc-down} gives
\[
 \|P_Nf_N-f\|_{H^j}\le\|f_N-f\|_{H^j}
 +\frac{\sqrt2}{N}\|f\|_{H^{j+1}}\longrightarrow0
\]
uniformly on~$[0,T]$. This applies to $f=u\cdot\nabla u$ with
$j=s-2$ and to $f=\Div(\Sop n)$ with $j=s-3$, because $u$ is bounded
in $H^s$ and, by Lemma~\ref{lem:rn}, $n$ is bounded in~$H^{s-1}$.
Since also $P_Nu_0\to u_0$ in $H^s$, we obtain
\[
 u(t)=u_0+\int_0^t\bigl(-u\cdot\nabla u
   +\kappa\,\Div(\Sop n)\bigr)\dtau
 \qquad\text{in }H^{s-3},\quad 0\le t\le T .
\]
Thus, $u(0)=u_0$, and $u$ satisfies \eqref{eq:main-n} in the sense of
distributions. Since $u\in C([0,T];H^{s-1})$ with $s-1\ge3$ and
$r>0$, the function $u$ is a solution in the sense of
Definition~\ref{def:solution}.

Finally, let $u_0\in H^k$ for an integer $k>s$. By
\eqref{eq:gal-high} and $\|P_Nu_0\|_{H^k}\le\|u_0\|_{H^k}$, the
sequence $(u_N)$ is bounded in $C([0,T];H^k)$ and $(n_N)$ is bounded
in $L^2(0,T;H^k)$. As above, it follows that $u(t)\in H^k$ for every
$t\in[0,T]$, that $n\in L^2(0,T;H^k)$, and that \eqref{eq:sm-high}
holds. Then $\partial_tu=-u\cdot\nabla u+\kappa\,\Div(\Sop n)$ belongs
to $L^2(0,T;H^{k-1})$, so that $u\in C([0,T];H^{k-1})$.
\end{proof}

\section{Uniqueness, stability, and proofs of the main results}
\label{sec:proofs}

In this section, we establish the uniqueness and the stability of
solutions in $L^2$ and prove Theorems~\ref{thm:main}
and~\ref{thm:continuation}, Corollary~\ref{cor:hibler}, and
Proposition~\ref{prop:generic}.

We begin with the uniqueness and the stability in~$L^2$. The following
proposition is a consequence of the identity~\eqref{eq:two-point}.

\begin{prop}\label{prop:L2}
Let $T'>0$, and let $u_1,u_2$ be two solutions of \eqref{eq:main}
on $[0,T']$ in the sense of Definition~\ref{def:solution}. Let
$r_i=r[u_i]$, $n_i=n[u_i]$, $w=u_1-u_2$, and $V=n_1-n_2$.
Then, for $0\le t\le T'$,
\begin{equation}\label{eq:L2}
 \|w(t)\|_{L^2}^2
 +\kappa\int_0^t\!\!\int_{\TT^2}(r_1+r_2)|V|^2\dx\dtau
 \le\|w(0)\|_{L^2}^2
 \exp\Bigl(3\int_0^t\bigl(\|\nabla u_1\|_{L^\infty}
   +\|\nabla u_2\|_{L^\infty}\bigr)\dtau\Bigr).
\end{equation}
In particular, $u_1=u_2$ on $[0,T']$ if $u_1(0)=u_2(0)$.
\end{prop}

\begin{proof}
Since $Q_i=\Sop\,\DD u_i\in C([0,T'];H^2)$ is continuous on
$[0,T']\times\TT^2$ and vanishes nowhere, $r_i$ is bounded from below by
a positive constant. By Lemma~\ref{lem:differences} with $j=2$, it
follows that $n_i\in C([0,T'];H^2)$. Hence, the right-hand side of
\eqref{eq:main-n} and the term $u_i\cdot\nabla u_i$ belong to
$C([0,T'];H^1)$, so that $u_i\in C^1([0,T'];H^1)$ and
\begin{equation}\label{eq:difference-eq}
 \partial_tw+u_1\cdot\nabla w+w\cdot\nabla u_2=\kappa\,\Div(\Sop V)
 \qquad\text{in }C([0,T'];H^1).
\end{equation}
Taking the $L^2$ inner product with $w$, integrating by parts, and
using the self-adjointness of $\Sop$, $\Sop\,\DD w=Q_1-Q_2$, and the
identity \eqref{eq:two-point}, we obtain
\[
 \kappa\langle \Div(\Sop V),w\rangle=-\kappa\int_{\TT^2}V:(Q_1-Q_2)\dx
 =-\frac\kappa2\int_{\TT^2}(r_1+r_2)|V|^2\dx .
\]
Moreover,
$\langle u_1\cdot\nabla w,w\rangle=-\frac12\int_{\TT^2}(\Div u_1)|w|^2\dx$
and
$|\langle w\cdot\nabla u_2,w\rangle|\le\sqrt2\|\nabla u_2\|_{L^\infty}
\|w\|_{L^2}^2$. Therefore,
\[
 \ddt\|w\|_{L^2}^2+\kappa\int_{\TT^2}(r_1+r_2)|V|^2\dx
 \le3\bigl(\|\nabla u_1\|_{L^\infty}
   +\|\nabla u_2\|_{L^\infty}\bigr)\|w\|_{L^2}^2,
\]
and \eqref{eq:L2} follows from Gr\"onwall's inequality.
\end{proof}

Together with the existence result of Section~\ref{sec:existence},
Proposition~\ref{prop:L2} gives Theorem~\ref{thm:main}.

\begin{proof}[Proof of Theorem~\ref{thm:main}]
Let $s\ge4$, $M>0$, and $d_*>0$ be given, let $R$ and $\delta$ be
defined by \eqref{eq:R-delta}, and let $T$, $C_0$, and $C_k$ be the
constants of Proposition~\ref{prop:galerkin}. In this proof, $C$
denotes a constant that depends only on $s,e,\kappa,M$, and~$d_*$.

Let $u_0\in\B_s(M,d_*)$. Proposition~\ref{prop:existence} provides a
solution $u\in L^\infty(0,T;H^s)\cap C([0,T];H^{s-1})$ of
\eqref{eq:main} on $[0,T]$ with $u(0)=u_0$ which satisfies
\eqref{eq:sm-bounds}. Since $R=2(1+M)$, this gives
$n\in L^2(0,T;H^s)$, \eqref{eq:reg-gap}, and \eqref{eq:reg-R}. By
\eqref{eq:main-n} and the algebra property of $H^{s-1}$,
\[
 \|\partial_tu\|_{H^{s-1}}\le C\|u\|_{H^s}^2+3\kappa\|n\|_{H^s},
\]
so that $\partial_tu\in L^2(0,T;H^{s-1})$. By
Proposition~\ref{prop:L2}, $u$ is the only solution on $[0,T]$ with
the initial value~$u_0$.

Next, let $u$ and $v$ be the solutions with the initial values
$u_0,v_0\in\B_s(M,d_*)$. By the Sobolev embedding and
\eqref{eq:reg-R}, $\|\nabla u\|_{L^\infty}+\|\nabla v\|_{L^\infty}\le C$
on $[0,T]$, so that \eqref{eq:L2} gives the first inequality in
\eqref{eq:lipschitz}. The second inequality follows from the first
one, \eqref{eq:reg-R}, and the interpolation inequality
\[
 \|f\|_{H^{s-1}}\le C\|f\|_{L^2}^{1/s}\|f\|_{H^s}^{1-1/s},
 \qquad f\in H^s .
\]

Finally, if $u_0\in H^k$ for an integer $k>s$, then
$u\in L^\infty(0,T;H^k)\cap C([0,T];H^{k-1})$ and
$n\in L^2(0,T;H^k)$ by Proposition~\ref{prop:existence}. If $u_0$ is
smooth, this holds for every $k$. Since $r$ is bounded from below,
Lemma~\ref{lem:differences} then shows that $n\in C([0,T];H^k)$ for
every $k$, and differentiating the equation repeatedly with respect
to $t$, we obtain $\partial_t^ju\in C([0,T];H^k)$ for all $j$
and~$k$. Hence, $u\in C^\infty([0,T]\times\TT^2)$.
\end{proof}

\begin{rem}\label{rem:strong}
Theorem~\ref{thm:main} can be strengthened as follows: the solution
belongs to $C([0,T];H^s)$, and the map $u_0\mapsto(u,n)$ is continuous
from $\B_s(M,d_*)$, with the topology of $H^s$, into
$C([0,T];H^s)\times L^2(0,T;H^s)$. Note that the compactness argument
in the proof of
Proposition~\ref{prop:existence} gives only the weak continuity of
$u$ in time with values in~$H^s$, and \eqref{eq:L2} controls
differences of solutions only in norms weaker than the $H^s$ norm.
For uniformly parabolic equations, this gap is closed by the
dissipation, which bounds the solution in $L^2(0,T;H^{s+1})$; here,
the dissipation bounds only $n$ in $L^2(0,T;H^s)$. The stronger
statements can be proved in two steps.

First, one estimates differences of solutions in~$H^s$. Let $u_1$ and
$u_2$ be smooth solutions on $[0,T]$ with $r[u_i]\ge\delta$ and
$\|u_i\|_{H^s}\le R$, and let $w=u_1-u_2$, $n_i=n[u_i]$, and
$V=n_1-n_2$. Applying the cancellation in the proof of
Lemma~\ref{lem:coercivity} to both solutions, one obtains
\[
 \ddt\|w\|_{H^s}^2+\kappa\delta\|V\|_{H^s}^2
 \le C\bigl(1+\|n_1\|_{H^s}^2+\|n_2\|_{H^s}^2\bigr)\|w\|_{H^s}^2
 +C\bigl(1+\|u_2\|_{H^{s+1}}^2+\|n_2\|_{H^{s+1}}^2\bigr)
   \|w\|_{H^{s-1}}^2,
\]
where $C$ depends only on $s,e,\kappa,\delta$, and~$R$. Norms of
order $s+1$ of $u_2$ appear, which are not controlled for data in
$H^s$, but they are multiplied by the difference in the weaker norm
of~$H^{s-1}$.

Second, one uses the method of Bona and Smith \cite{BonaSmith1975},
in which the initial data, rather than the equation, are regularized.
The solution with the initial value $u_0$ is approximated by the
solutions $u^K$ with the initial values $P_Ku_0$, which are smooth.
Since $\|P_Ku_0\|_{H^{s+1}}\le2K\|u_0\|_{H^s}$, the norms of order
$s+1$ of $u^K$ are at most of order~$K$. On the other hand, for
$L\ge K$, the initial values $P_Lu_0$ and $P_Ku_0$ differ only by
Fourier modes with $|\xi|>K$, so that their distance in $L^2$ is at
most of order $K^{-s}\|(I-P_K)u_0\|_{H^s}$. By \eqref{eq:L2}, the same
holds for $u^L-u^K$, and since these differences are bounded
in~$H^s$, interpolation shows that $\|u^L-u^K\|_{H^{s-1}}$ is of
order $o(K^{-1})$. In the above estimate, the factors $K$ and $K^{-1}$
therefore cancel, and $u^L-u^K$ tends to zero in $C([0,T];H^s)$ as
$K\to\infty$, uniformly in $L\ge K$. Hence, $(u^K)$ is a Cauchy
sequence in $C([0,T];H^s)$, and its limit $u$ is continuous in time
with values in~$H^s$. The same comparison, applied to the approximate
solutions for two different initial values, gives the continuous
dependence on the data in~$H^s$. We do not present the details here.
\end{rem}

We now turn to the continuation criterion of
Theorem~\ref{thm:continuation}. The main step is to control the $H^s$
norm of a solution by a lower bound for $r$ and an upper bound for
the $W^{2,\infty}$ norm.

\begin{lem}\label{lem:apriori-Hs}
Let $s\ge4$ be an integer, let $T'>0$, and let
$u\in L^\infty(0,T';H^s)$ be a solution of \eqref{eq:main} on
$[0,T']$ such that
\[
 r[u]\ge\delta_0>0\quad\text{and}\quad
 \|u(t)\|_{W^{2,\infty}}\le\Lambda_0
 \qquad\text{on }[0,T']\times\TT^2 .
\]
Then
\begin{equation}\label{eq:apriori-Hs}
 1+\|u(t)\|_{H^s}^2
 \le\bigl(1+\|u(0)\|_{H^s}^2\bigr)\exp(C_\sharp t),
 \qquad0\le t\le T',
\end{equation}
where $C_\sharp=C(s,e,\kappa,\frac12\delta_0,2\Lambda_0)$ is the
constant of Proposition~\ref{prop:energy} for $k=s$.
\end{lem}

\begin{proof}
Since $u\in L^\infty(0,T';H^s)\cap C([0,T'];H^3)$, the function $u$
is weakly continuous with values in~$H^s$. Hence,
$y(t)=\|u(t)\|_{H^s}^2$ is finite for every $t\in[0,T']$, and $y$ is
lower semicontinuous. Let $t_1$ be the supremum of all $t\in[0,T']$
such that \eqref{eq:apriori-Hs} holds on~$[0,t]$. By the lower
semicontinuity of $y$, \eqref{eq:apriori-Hs} holds on~$[0,t_1]$.
Suppose that $t_1<T'$. Let $M_1=y(t_1)^{1/2}$, so that
$u(t_1)\in\B_s(M_1,\delta_0)$, and let $\tau>0$ be the time given by
Proposition~\ref{prop:galerkin} for the parameters $M_1$
and~$\delta_0$. By Propositions~\ref{prop:galerkin}
and~\ref{prop:existence}, there are smooth solutions $v_N$ of
\eqref{eq:galerkin} on $[0,\tau]$ with $v_N(0)=P_Nu(t_1)$ which are
bounded in $C([0,\tau];H^s)$ uniformly in $N$, and a subsequence of
$(v_N)$ converges in $C([0,\tau];H^{s-1})$ to a solution $v$ of
\eqref{eq:main} with $v(0)=u(t_1)$. The equation is autonomous, so
$t\mapsto u(t_1+t)$ is a solution with the same initial value, and by
Proposition~\ref{prop:L2}, $v(t)=u(t_1+t)$ for
$0\le t\le\tau':=\min\{\tau,T'-t_1\}$. Next, we apply
\eqref{eq:agmon} to the derivatives of order at most two, which gives
\[
 \|f\|_{W^{2,\infty}}\le C\|f\|_{H^2}^{1/2}\|f\|_{H^4}^{1/2}
 \le C\|f\|_{H^{s-1}}^{1/2}\|f\|_{H^s}^{1/2},\qquad f\in H^s .
\]
Therefore, $v_N\to v$ in $C([0,\tau'];W^{2,\infty})$ along the
subsequence, and $r[v_N]\to r[v]$ uniformly by \eqref{eq:d-lip}.
Hence, for all sufficiently large $N$ in the subsequence,
\[
 r[v_N]\ge\tfrac12\delta_0\quad\text{and}\quad
 \|v_N(t)\|_{W^{2,\infty}}\le2\Lambda_0
 \qquad\text{on }[0,\tau']\times\TT^2 .
\]
For such $N$, Proposition~\ref{prop:energy} with $k=s$ and
Gr\"onwall's inequality give
\[
 1+\|v_N(t)\|_{H^s}^2
 \le\bigl(1+\|P_Nu(t_1)\|_{H^s}^2\bigr)\exp(C_\sharp t)
 \le\bigl(1+y(t_1)\bigr)\exp(C_\sharp t),\qquad0\le t\le\tau' .
\]
Since $v_N(t)\to u(t_1+t)$ weakly in $H^s$ along the subsequence, the
same bound holds for $1+y(t_1+t)$. Using \eqref{eq:apriori-Hs} at
$t=t_1$, we find
$1+y(t_1+t)\le(1+y(0))\exp(C_\sharp(t_1+t))$ for
$0\le t\le\tau'$, which contradicts the definition of~$t_1$.
Hence, $t_1=T'$.
\end{proof}

\begin{proof}[Proof of Theorem~\ref{thm:continuation}]
By Theorem~\ref{thm:main}, $T^*>0$, and by
Proposition~\ref{prop:L2} two solutions with the initial value
$u_0$ coincide on their common interval of existence. Hence, there
is a unique function $u$ on $[0,T^*)$ which, for every $T<T^*$, is a
solution on $[0,T]$ and belongs to $L^\infty(0,T;H^s)$. Suppose that
$T^*<\infty$ and that \eqref{eq:blowup} fails. Then there are
$\delta_0>0$ and $\Lambda_0<\infty$ such that
\[
 r[u]\ge\delta_0\quad\text{and}\quad
 \|u(t)\|_{W^{2,\infty}}\le\Lambda_0
 \qquad\text{on }[0,T^*)\times\TT^2 ;
\]
indeed, this holds for $t$ close to $T^*$ by assumption, and on
$[0,T]$ for every $T<T^*$, because $r[u]$ is continuous and positive
on $[0,T]\times\TT^2$ and, by the Sobolev embedding,
$\|u(t)\|_{W^{2,\infty}}\le C\|u(t)\|_{H^s}$ is bounded on~$[0,T]$.
Applying Lemma~\ref{lem:apriori-Hs} on $[0,T']$ for every $T'<T^*$,
we get
\[
 \|u(t)\|_{H^s}\le M_*
 :=\bigl(1+\|u_0\|_{H^s}^2\bigr)^{1/2}\exp(\tfrac12C_\sharp T^*),
 \qquad0\le t<T^* .
\]
Now, let $\tau>0$ be the time given by Theorem~\ref{thm:main} for the
parameters $M_*$ and~$\delta_0$, and fix
$t_0\in[0,T^*)$ with $t_0>T^*-\tau$. Since
$u(t_0)\in\B_s(M_*,\delta_0)$, Theorem~\ref{thm:main} provides a
solution $v\in L^\infty(0,\tau;H^s)$ on $[0,\tau]$ with
$v(0)=u(t_0)$. The function that equals $u$ on $[0,t_0]$ and
$v(\cdot-t_0)$ on $[t_0,t_0+\tau]$ belongs to
$L^\infty(0,t_0+\tau;H^s)\cap C([0,t_0+\tau];H^3)$, has a nowhere
vanishing strain rate, and satisfies the integrated form of
\eqref{eq:main-n}; it is therefore a solution on $[0,t_0+\tau]$
with initial value~$u_0$. Since $t_0+\tau>T^*$, this contradicts
the definition of~$T^*$.
\end{proof}

Next, we turn to the equation \eqref{eq:cap-eq}, in which the
viscosities are bounded as in the upper-capped law \eqref{eq:H-cap} or
the two-sided capped law \eqref{eq:H-cap2}.

\begin{proof}[Proof of Corollary~\ref{cor:hibler}]
By the Sobolev embedding, $\|f\|_{W^{1,\infty}}\le C_1\|f\|_{H^3}$
for all $f\in H^3$, where $C_1$ is an absolute constant. Let
$c_0=4C_1$. By \eqref{eq:d-norm}, this inequality, and
\eqref{eq:reg-R},
\[
 d(\DD u)\le\sqrt2|\nabla u|\le2\|u\|_{W^{1,\infty}}
 \le2C_1\|u\|_{H^s}\le c_0(1+M)
 \qquad\text{on }[0,T]\times\TT^2 .
\]
Together with \eqref{eq:reg-gap} and \eqref{eq:two-sided-cond}, this
gives $\Delta_{\min}\le d(\DD u)\le\Delta_{\max}$ on
$[0,T]\times\TT^2$; in particular, $\Delta_{\min}\le\Delta_{\max}$.
Hence, the denominator in \eqref{eq:cap-eq} is equal to $d(\DD u)$,
and $u$ solves \eqref{eq:cap-eq}.

For the uniqueness, let
$\Sigma(M)=\Lop M/\min\{\max\{d(M),\Delta_{\min}\},
\Delta_{\max}\}$ for $M\in\Sym$, and for $\varrho>0$ let
$\pi_\varrho$ denote the metric projection of $\Sym$ onto the
closed ball $\{|Q|\le\varrho\}$, that is,
$\pi_\varrho(Q)=\varrho\,Q/\max\{|Q|,\varrho\}$. Since
$d(M)=|\Sop M|$ and $\Lop=\Sop^2$, distinguishing the cases
$|Q|\le\Delta_{\min}$,
$\Delta_{\min}\le|Q|\le\Delta_{\max}$, and
$|Q|\ge\Delta_{\max}$ for $Q=\Sop M$, one checks that
\begin{equation}\label{eq:Sigma-proj}
 \Sigma(M)=\Sop\,\Theta(\Sop M),\qquad\text{where}\qquad
 \Theta(Q)=\frac{1}{\Delta_{\min}}\,\pi_{\Delta_{\min}}(Q)
  +\frac{1}{\Delta_{\max}}\bigl(Q-\pi_{\Delta_{\max}}(Q)\bigr),
\end{equation}
and the last term is absent if $\Delta_{\max}=\infty$.
If $\pi$ is the projection onto a closed convex set, then both
$\pi$ and $I-\pi$ are Lipschitz continuous and monotone. Hence,
$\Sigma$ is Lipschitz continuous on $\Sym$, and
\begin{equation}\label{eq:Sigma-mono}
 \bigl(\Sigma(M_1)-\Sigma(M_2)\bigr):(M_1-M_2)
 =\bigl(\Theta(\Sop M_1)-\Theta(\Sop M_2)\bigr)
   :(\Sop M_1-\Sop M_2)\ge0 .
\end{equation}
Let $v\in C([0,T];H^3)$ satisfy \eqref{eq:cap-eq} in the
sense of distributions, with $v(0)=u_0$. Since $\Sigma$ is
Lipschitz continuous and $\DD v\in C([0,T];H^2)$, we have
$\Sigma(\DD v)\in L^\infty(0,T;H^1)$. By the equation,
$\partial_tv\in L^\infty(0,T;L^2)$, and the same holds for~$u$.
Thus, $w=u-v$ is Lipschitz continuous with values in $L^2$, and
for almost every $t$
\begin{align*}
 \frac12\ddt\|w\|_{L^2}^2
 &=-\langle u\cdot\nabla w+w\cdot\nabla v,w\rangle
  -\kappa\int_{\TT^2}\bigl(\Sigma(\DD u)-\Sigma(\DD v)\bigr):\DD w\dx\\
 &\le\tfrac32\bigl(\|\nabla u\|_{L^\infty}
   +\|\nabla v\|_{L^\infty}\bigr)\|w\|_{L^2}^2,
\end{align*}
where we integrated by parts and used \eqref{eq:Sigma-mono}. Since
$w(0)=0$, Gr\"onwall's inequality gives $w=0$.
\end{proof}

\begin{rem}\label{rem:projection}
By \eqref{eq:Sigma-proj}, the upper cap in \eqref{eq:H-cap} replaces
the direction $n=Q/|Q|$ in \eqref{eq:main-n} by the projection of
$Q/\Delta_{\min}$ onto the closed unit ball of~$\Sym$, while the
lower bound for the viscosity adds a linear viscous response at
strain rates above~$\Delta_{\max}$. In particular, the capped laws
are monotone, as is the unregularized one. For the two-sided capped law,
this was also shown in~\cite[Lemma~2]{DingelDisser2025}.
\end{rem}

It remains to show that the condition on the initial strain rate is
satisfied by generic data.

\begin{proof}[Proof of Proposition~\ref{prop:generic}]
\emph{Openness.} Let $\phi\in H^s$ with
$\min_{\TT^2}d(\DD\phi)=d_0>0$. By \eqref{eq:d-lip} and
the Sobolev embedding, every $\phi'\in H^s$ satisfies
$|d(\DD\phi')-d(\DD\phi)|\le C\|\phi'-\phi\|_{H^s}$ on
$\TT^2$, so that $\min_{\TT^2}d(\DD\phi')\ge\frac12d_0$ if
$\|\phi'-\phi\|_{H^s}$ is sufficiently small.

\emph{Density.} Let $\phi\in H^s$. Since $s\ge4$, we
have $\phi\in C^2(\TT^2)$. Consider the six vector fields
\begin{gather*}
 \psi_1=(\sin x_1,0),\qquad\psi_2=(\cos x_1,0),\qquad
 \psi_3=(0,\sin x_2),\\
 \psi_4=(0,\cos x_2),\qquad\psi_5=(\sin x_2,0),\qquad\text{and}\qquad
 \psi_6=(\cos x_2,0).
\end{gather*}
With
$E_{11}=\bigl(\begin{smallmatrix}1&0\\0&0\end{smallmatrix}\bigr)$,
$E_{22}=\bigl(\begin{smallmatrix}0&0\\0&1\end{smallmatrix}\bigr)$,
and
$E_{12}=\bigl(\begin{smallmatrix}0&1\\1&0\end{smallmatrix}\bigr)$,
their strain rates are
\[
 \cos x_1\,E_{11},\quad-\sin x_1\,E_{11},\quad
 \cos x_2\,E_{22},\quad-\sin x_2\,E_{22},\quad
 \tfrac12\cos x_2\,E_{12},\quad\text{and}\quad-\tfrac12\sin x_2\,E_{12},
\]
respectively, which span $\Sym$ at every point of~$\TT^2$. Define
\[
 \Phi:\TT^2\times\R^6\to\Sym\cong\R^3\qquad\text{by}\qquad
 \Phi(x,c)=\DD\phi(x)+\sum_{i=1}^6c_i\,\DD\psi_i(x).
\]
Then $\Phi$ is of class $C^1$, and for every $(x,c)$ its
derivative with respect to $c$ is onto. Thus, $0$ is a regular
value of $\Phi$, and $Z=\Phi^{-1}(0)$ is either empty or a
$C^1$ submanifold of $\TT^2\times\R^6$ of dimension $8-3=5$. Let
$Z'\subset\R^6$ be the image of $Z$ under the projection
$(x,c)\mapsto c$. Since this projection is a $C^1$ map on a manifold
of dimension five, $Z'$ has Lebesgue measure zero. For $c\notin Z'$,
the strain rate of $\phi_c=\phi+\sum_ic_i\psi_i$ vanishes nowhere, and
$\min_{\TT^2}d(\DD\phi_c)>0$ by continuity and compactness. Since
$Z'$ has measure zero, there are such $c$ with $|c|$
arbitrarily small, and
$\|\phi_c-\phi\|_{H^s}\le C_s|c|$.
\end{proof}

\section{The coupled system}
\label{sec:coupled}

This section is devoted to the system in which the thickness and the
compactness evolve. We start with the formal computation behind the
difficulty (D3), which shows that, without diffusion in the equations
for $h$ and $A$, the linearization of the coupled system with frozen
coefficients is ill-posed in divergent flow. This is why $h$ and $A$
are kept constant in Theorem~\ref{thm:main}. Then we show that the
diffusion bounds the growth rate of the unstable perturbations and
prove the a priori estimate of Theorem~\ref{thm:coupled}.

We consider \eqref{eq:H-mom}--\eqref{eq:H-A} without external forces
and thermodynamic sources, with constants $\nu_i,\mu_i\ge0$ in the
diffusion terms, so that the equations for $h$ and $A$ are the last
two equations in \eqref{eq:coupled}. Denote
$D_t=\partial_t+u\cdot\nabla$. Since
$\Div(PG)=P\,\Div G+G\nabla P$ for a symmetric matrix field $G$,
\eqref{eq:sigma-compact} and \eqref{eq:Qrn} give
\begin{equation}\label{eq:coupled-P}
 D_tu=\frac{P}{2\rho h}\,\Div(\Sop n)
  +\frac{1}{2\rho h}\,(\Sop n-I)\nabla P .
\end{equation}
By \eqref{eq:H-P}, we have $P/(2\rho h)=\kappa(A)$ and
$\nabla P=P\,\nabla q$, with $\kappa(A)$ and $q$ as in
\eqref{eq:kappa-q}. Thus, \eqref{eq:coupled-P} is the first equation
in \eqref{eq:coupled}.

We begin with the case without diffusion, that is, $\nu_i=\mu_i=0$
for $i=1,2$. The following computation is
formal: we freeze the coefficients and keep only the terms of the
highest order. Since $D_th=-h\,\Div u$ and $D_tA=-A\,\Div u$ in this
case, \eqref{eq:H-P} gives
\[
 D_tP=-P(1+c_*A)\,\Div u .
\]
We linearize around a background state $(\bar u,\bar h,\bar A)$ with
$\bar r=d(\DD\bar u)>0$, for which we denote
\[
 \bar P=P(\bar h,\bar A),\qquad
 \bar n=\frac{\Sop\,\DD\bar u}{\bar r},\qquad\text{and}\qquad
 B=\bar P\,(1+c_*\bar A) .
\]
Recall from Lemma~\ref{lem:derivative}\,(i) that the derivative of
$M\mapsto\Sop n$ at $\DD\bar u$ equals
$\bar r^{-1}\Sop\,\Pi_{\bar n}^\perp\Sop$. The perturbation
$\tilde u$ of the velocity therefore satisfies
\[
 \partial_t\tilde u
 =\frac{\bar P}{2\rho\bar h\,\bar r}\,
   \Div\bigl(\Sop\,\Pi_{\bar n}^\perp\Sop\,\DD\tilde u\bigr)
  +\frac{1}{2\rho\bar h}\,(\Sop\bar n-I)\nabla\tilde P ,
\]
while for the perturbation $\tilde P$ of the strength we have
\[
 \partial_t\tilde P=-B\,\Div\tilde u .
\]
Here the coefficients are frozen, and we use the comoving frame.

Assume that $\det\DD\bar u\le0$ at the point under consideration. By
Lemma~\ref{lem:derivative}\,(ii), there are nonzero
$a,\xi\in\R^2$ such that $a\odot\xi=\DD\bar u$, and we may assume that
$|\xi|=1$. Then
\[
 a\cdot\xi=\Div\bar u,\qquad
 a\cdot(\Sop\bar n)\xi=\Sop\bar n:\DD\bar u=\bar r,
 \qquad\text{and}\qquad
 |a|^2=e^2\bigl(\bar r^2-(\Div\bar u)^2\bigr)>0 .
\]
The last identity follows from
$|a\odot\xi|^2=\frac12\bigl(|a|^2+(a\cdot\xi)^2\bigr)$,
\eqref{eq:orth}, and \eqref{eq:Ld}. For $k>0$, consider
\[
 \tilde u=y\exp(\lambda t+ik\xi\cdot x)
 \qquad\text{and}\qquad
 \tilde P=p\exp(\lambda t+ik\xi\cdot x) ,
\]
where $y$ is a complex vector and $p$ and $\lambda$ are complex
numbers. The equations for $\tilde u$ and $\tilde P$ become
\begin{equation}\label{eq:modes}
 (\lambda+k^2\Gamma)\,y=ikp\,b
 \qquad\text{and}\qquad
 \lambda p=-ikB\,(\xi\cdot y) ,
\end{equation}
where
$\Gamma y=\bar P\,(2\rho\bar h\,\bar r)^{-1}
\bigl(\Sop\,\Pi_{\bar n}^\perp\Sop\,(y\odot\xi)\bigr)\xi$ and
$b=(2\rho\bar h)^{-1}(\Sop\bar n-I)\xi$.
By Lemma~\ref{lem:derivative}\,(i) and $\DD\bar u=a\odot\xi$, the
matrix $\Gamma$ is symmetric and positive semidefinite, and its kernel
is spanned by~$a$. Let $f$ be a unit vector orthogonal to~$a$, so that
$\Gamma f=\chi f$ with $\chi>0$. Thus, the stress term does not damp
the component of $\tilde u$ in the direction of~$a$, and it damps the
orthogonal component at the rate~$\chi k^2$. Decomposing $y$ in the
directions of $a$ and $f$ and eliminating $p$, we find, using the
identities above and
$(\Sop\bar n)\xi=\bar r^{-1}\bigl(e^{-2}a+(\Div\bar u)\,\xi\bigr)$,
that, for $\operatorname{Re}\lambda>0$, the system \eqref{eq:modes}
has a nonzero solution $(y,p)$ if and only if
\begin{equation}\label{eq:disp-nodiff}
 \lambda^2
 =k^2\Bigl(c_g^2-c_\perp^2\,\frac{\lambda}{\lambda+\chi k^2}\Bigr),
\end{equation}
where
\[
 c_g^2=\frac{B}{2e^2\rho\bar h}\,
   \frac{\Div\bar u}{\bar r+\Div\bar u}
 \qquad\text{and}\qquad
 c_\perp^2=\frac{B}{2\rho\bar h}\Bigl(1-\frac{\Div\bar u}{\bar r}\Bigr)
   (\xi\cdot f)^2\ge0 .
\]

Since $\bar r>|\Div\bar u|$, the sign of $c_g^2$ is the sign of~$\Div\bar u$. If $\Div\bar u>0$, then the difference of the two sides
of \eqref{eq:disp-nodiff} is increasing in $\lambda>0$, and
\eqref{eq:disp-nodiff} has exactly one positive root $\lambda_+(k)$.
Since $c_gk-c_\perp^2/\chi\le\lambda_+(k)\le c_gk$,
the perturbation grows at a rate which is unbounded as $k\to\infty$.
If $\Div\bar u\le0$, then \eqref{eq:disp-nodiff} has no root with
$\operatorname{Re}\lambda>0$, as one sees by dividing by $\lambda$ and
taking the real part. If $\det\DD\bar u>0$, there is no such pair~$a,\xi$. In this case, the stress term is elliptic at this point by
Lemma~\ref{lem:derivative}\,(ii), and the coupling terms are of lower order.
Thus, the perturbations grow at the points where
\[
 \Div\bar u>0\qquad\text{and}\qquad\det\DD\bar u\le0 .
\]

An example is the uniaxial divergent flow $\bar u=(\bar v(x_1),0)$
with $\partial_1\bar v>0$. In this case,
$\bar r=\sqrt{1+e^{-2}}\,\Div\bar u$, and thus
\[
 c_g^2=\frac{\gamma_+B}{\rho\bar h},
 \qquad\text{where}\qquad
 \gamma_+=\tfrac12\bigl(\sqrt{1+e^{-2}}-1\bigr)>0 .
\]
By \eqref{eq:sigma-compact}, $\gamma_+P$ is the stress component
$\sigma_{11}$ in this flow, independently of the magnitude
of~$\partial_1\bar v$; this is the mechanism described in
\cite{Gray1999}. Moreover, $a$ and $\xi$ are parallel in this flow, so
that $c_\perp=0$ and $\lambda_+(k)=c_gk$. In general, $c_g^2$ depends on $\DD\bar u$ only
through the ratio $\Div\bar u/\bar r$. Hence, a lower bound on the
strain rate does not exclude this instability, which is caused by the
dependence of $P$ on the transported quantities $h$ and~$A$.

On the torus, such points always exist for the velocities considered
in Theorem~\ref{thm:main}, unless the divergence is identically zero.
Indeed, let $u\in C^1(\TT^2)$ be such that $\DD u$ vanishes
nowhere and $\Div u$ is not identically zero. Since
$\int_{\TT^2}\Div u\dx=0$, the set
$U=\{x\in\TT^2:\Div u(x)>0\}$ is open, nonempty, and different
from~$\TT^2$. Let $x_0$ be a boundary point of~$U$. Then
$\Div u(x_0)=0$ and $\DD u(x_0)\ne0$, so that
\mbox{$\det\DD u(x_0)=-\frac12|\DD u(x_0)|^2<0$}. By continuity,
$\det\DD u<0$ in a neighborhood of $x_0$, which contains points
of~$U$. The same argument applies in a bounded connected domain if
$u$ vanishes on the boundary.

If $\Delta$ is regularized by a positive parameter, as in
\cite{BrandtEtAl2022,LiuThomasTiti2022,Brandt2025}, then the momentum
equation is parabolic, and the growth rate of the above perturbations
is bounded uniformly in~$k$, by a constant that tends to infinity as
the regularization is removed. This is consistent with the
well-posedness results for the regularized coupled systems in these
papers. The upper cap \eqref{eq:H-cap} does not change the
computation where $\bar r>\Delta_{\min}$. Without such a
regularization and without diffusion in the equations for $h$ and $A$,
we do not expect the coupled system to be well-posed in Sobolev spaces
on the torus.

Under assumption (A1), the strength is a given constant. Then
$\tilde P=0$, and the perturbations considered above do not grow. For
example, for a uniaxial flow $u=(v(t,x_1),0)$ with $\partial_1v$ of
one sign, locally or in a nonperiodic setting, the direction $n$ is
constant, and \eqref{eq:main} reduces to Burgers' equation
$\partial_tv+v\,\partial_1v=0$. This is why
Theorem~\ref{thm:main} is compatible with the ill-posedness of the
coupled model in divergent flow.

Next, we examine the effect of the diffusion on this computation. Let
$\nu_i,\mu_i\ge0$ with $\nu_i+\mu_i>0$ for $i=1,2$. To the highest
order, the perturbations $\tilde h$ and $\tilde A$ of the thickness
and the compactness satisfy
\[
 \partial_t\tilde h=-\bar h\,\Div\tilde u+\mathcal K_1\tilde h
 \qquad\text{and}\qquad
 \partial_t\tilde A=-\bar A\,\Div\tilde u+\mathcal K_2\tilde A ,
\]
and $\tilde P=\bar P\,(\tilde h/\bar h+c_*\tilde A)$ by
\eqref{eq:H-P}. Consider the perturbations introduced above, with
$\tilde h$ and $\tilde A$ proportional to
$\exp(\lambda t+ik\xi\cdot x)$. On such functions, $\mathcal K_i$ acts
as the multiplication by $-d_i$, where
\[
 d_i=\nu_ik^2+\mu_ik^4>0,\qquad i=1,2 .
\]
For $\operatorname{Re}\lambda>0$, the second equation in
\eqref{eq:modes} is then replaced by
$p=-ikB\,F(\lambda)\,(\xi\cdot y)$, where
\[
 F(\lambda)=\frac{\theta}{\lambda+d_1}+\frac{1-\theta}{\lambda+d_2}
 \qquad\text{and}\qquad\theta=\frac{1}{1+c_*\bar A}\in(0,1] ,
\]
and the same computation as above shows that the solutions with
$\operatorname{Re}\lambda>0$ are determined by the equation
\begin{equation}\label{eq:dispersion}
 \frac{\lambda}{F(\lambda)}
 =k^2\Bigl(c_g^2-c_\perp^2\,\frac{\lambda}{\lambda+\chi k^2}\Bigr) .
\end{equation}
Without diffusion, that is, for $d_1=d_2=0$, we have
$F(\lambda)=1/\lambda$, and \eqref{eq:dispersion} becomes
\eqref{eq:disp-nodiff}. Comparing the imaginary parts of the two sides
of \eqref{eq:dispersion}, we see that every root with
$\operatorname{Re}\lambda>0$ is real. For
$\lambda>0$, the left-hand side of \eqref{eq:dispersion} is
increasing, tends to zero as $\lambda\to0$, and is at least
$\lambda^2$, while the right-hand side
is nonincreasing and at most~$c_g^2k^2$. Hence, \eqref{eq:dispersion}
has no root with $\operatorname{Re}\lambda>0$ if $\Div\bar u\le0$, and
exactly one such root $\lambda$ if $\Div\bar u>0$, which does not
exceed the positive root $\lambda_+(k)$ of \eqref{eq:disp-nodiff}. In
the latter case, since also $F(\lambda)\le1/\min\{d_1,d_2\}$, we obtain
\[
 \lambda\le\min\Bigl\{c_gk,\,
   \frac{c_g^2}{\min_{i=1,2}\,(\nu_i+\mu_ik^2)}\Bigr\}
 \qquad\text{for all }k>0 ,
\]
and the right-hand side is bounded uniformly in~$k$. Thus, the
perturbations still grow in divergent
flow, but the diffusion does not increase their growth rate, and it
makes this rate bounded uniformly in $k$, by a constant that tends to
infinity as $\nu_1+\mu_1\to0$ or $\nu_2+\mu_2\to0$. Such a bounded
growth rate is compatible with well-posedness.
Theorem~\ref{thm:coupled}, to which we now turn, is the corresponding
a priori estimate for the nonlinear system.

In the rest of this section, $\nu_i,\mu_i\ge0$ and $\nu_i+\mu_i>0$
for $i=1,2$. As in
Section~\ref{sec:apriori}, the main step is a coercivity estimate for
the stress term. Since the coefficient $\kappa(A)$ in
\eqref{eq:coupled} is not constant, we need the following weighted
version of Lemma~\ref{lem:coercivity}.

\begin{lem}\label{lem:coercivity-w}
Let $\delta,\Lambda>0$ and $0<\omega_0\le\omega_1$, let
$u\in C^\infty(\TT^2)$ satisfy \eqref{eq:hyp}, and let
$\omega\in C^\infty(\TT^2)$ satisfy
\begin{equation}\label{eq:weight}
 \omega\ge\omega_0\quad\text{on }\TT^2\qquad\text{and}\qquad
 \|\omega\|_{W^{1,\infty}}\le\omega_1 .
\end{equation}
Then, for every integer $k\ge0$,
\begin{equation}\label{eq:coercivity-w}
 \sum_{|\alpha|\le k}\int_{\TT^2}\omega\,
   \partial^\alpha Q:\partial^\alpha n\dx
 \ge\frac{\omega_0\delta}2\|n\|_{H^k}^2
   -C(k,e,\delta,\Lambda,\omega_0,\omega_1)
    \bigl(1+\|u\|_{H^k}^2\bigr).
\end{equation}
\end{lem}

\begin{proof}
We follow the proof of Lemma~\ref{lem:coercivity} and use the notation
introduced there; $C$ denotes a constant that depends only on
$k,e,\delta,\Lambda$, and~$\omega_1$. For $\alpha=0$, we have
$\int_{\TT^2}\omega\,Q:n\dx=\int_{\TT^2}\omega r\dx
\ge\omega_0\delta\|n\|_{L^2}^2$. Next, let $1\le|\alpha|=j\le k$. By
\eqref{eq:coer-leibniz},
\begin{align*}
 \int_{\TT^2}\omega\,\partial^\alpha Q:\partial^\alpha n\dx
 &=\int_{\TT^2}\omega r|\partial^\alpha n|^2\dx
 +\int_{\TT^2}\omega\,\partial^\alpha r\,(n:\partial^\alpha n)\dx
 +\int_{\TT^2}\omega\,\cR_\alpha:\partial^\alpha n\dx\\
 &=:I_1^\omega+I_2^\omega+I_3^\omega .
\end{align*}
Since $\omega r\ge\omega_0\delta$ and $0<\omega\le\omega_1$, we have
$I_1^\omega\ge\omega_0\delta\|\partial^\alpha n\|_{L^2}^2$, and the
bound for $\cR_\alpha$ in the proof of Lemma~\ref{lem:coercivity}
gives $|I_3^\omega|\le C(1+\|u\|_{H^k})\|n\|_{H^k}$. For $j=1$, we have
$I_2^\omega=0$ by \eqref{eq:unit}. For $j\ge2$, we use \eqref{eq:unit}
and integrate by parts as in \eqref{eq:coer-ibp}. Now the derivative
$\partial_\ell$ also falls on the weight, and we get
\[
 I_2^\omega
 =-\int_{\TT^2}\omega\,\partial^{\alpha'}r\;\partial_\ell G_\alpha\dx
  -\int_{\TT^2}\partial_\ell\omega\;\partial^{\alpha'}r\;G_\alpha\dx .
\]
The first term is bounded as in the proof of
Lemma~\ref{lem:coercivity}. For the second term, we note that each
term of $G_\alpha$ is a product of two derivatives of $n$, each of
order at least one, of total order~$j$, so that
$\|G_\alpha\|_{L^2}\le C\|\nabla n\|_{L^\infty}\|n\|_{H^{j-1}}$ by
\eqref{eq:prod-interior}. By \eqref{eq:rn-pointwise} and
\eqref{eq:rn-sobolev}, we obtain
\[
 |I_2^\omega|
 \le C\omega_1\|r\|_{H^{j-1}}\|\nabla n\|_{L^\infty}\|n\|_{H^j}
 \le C\bigl(1+\|u\|_{H^k}\bigr)\|n\|_{H^k} .
\]
Summing over $|\alpha|\le k$, we get
\[
 \sum_{|\alpha|\le k}\int_{\TT^2}\omega\,
   \partial^\alpha Q:\partial^\alpha n\dx
 \ge\omega_0\delta\|n\|_{H^k}^2
   -C\bigl(1+\|u\|_{H^k}\bigr)\|n\|_{H^k},
\]
and \eqref{eq:coercivity-w} follows from Young's inequality.
\end{proof}

Given a smooth solution $(u,h,A)$ of \eqref{eq:coupled} and an
integer $k\ge0$, we introduce the quantities
\begin{equation}\label{eq:ED}
\begin{aligned}
 \mathcal E_k&=\|u\|_{H^k}^2+\|h\|_{H^k}^2+\|A\|_{H^k}^2,\\
 \cD_k&=\|n\|_{H^k}^2+\nu_1\|\nabla h\|_{H^k}^2
   +\mu_1\|\Delta_xh\|_{H^k}^2+\nu_2\|\nabla A\|_{H^k}^2
   +\mu_2\|\Delta_xA\|_{H^k}^2 .
\end{aligned}
\end{equation}
Since $\nu_i+\mu_i>0$, they control the gradients of $h$ and~$A$.
More precisely,
\begin{equation}\label{eq:grad-control}
 \|\nabla h\|_{H^k}^2+\|\nabla A\|_{H^k}^2
 \le C(\nu_1,\nu_2,\mu_1,\mu_2)\bigl(\cD_k+\mathcal E_k\bigr).
\end{equation}
Indeed, if $\nu_1>0$, then
$\|\nabla h\|_{H^k}^2\le\nu_1^{-1}\cD_k$. If $\nu_1=0$, then
$\mu_1>0$, and since
$\|\nabla\partial^\alpha h\|_{L^2}^2
=-\langle\partial^\alpha h,\Delta_x\partial^\alpha h\rangle$ for every
multiindex $\alpha$, we get
\[
 \|\nabla h\|_{H^k}^2\le\|h\|_{H^k}\|\Delta_xh\|_{H^k}
 \le\frac12\,\mathcal E_k+\frac1{2\mu_1}\,\cD_k .
\]
The same argument applies to~$A$. The next proposition is the analog
of Proposition~\ref{prop:energy} for the coupled system.

\begin{prop}\label{prop:energy-coupled}
Let $\delta,\Lambda>0$, and let $(u,h,A)$ be a smooth solution of
\eqref{eq:coupled} on an interval $\mathcal I$ such that, for every
$t\in\mathcal I$,
\begin{equation}\label{eq:hyp-coupled}
 r\ge\delta\quad\text{and}\quad h\ge\delta\quad\text{on }\TT^2,
 \qquad\text{and}\qquad
 \|u\|_{W^{2,\infty}}+\|h\|_{W^{1,\infty}}+\|A\|_{W^{1,\infty}}
 \le\Lambda .
\end{equation}
Then, for every integer $k\ge0$ and all $t\in\mathcal I$,
\begin{equation}\label{eq:energy-coupled}
 \ddt\mathcal E_k+c_0\,\cD_k\le C\bigl(1+\mathcal E_k\bigr),
\end{equation}
where $c_0>0$ and $C$ depend only on
$k,e,\kappa_*,c_*,\nu_1,\nu_2,\mu_1,\mu_2,\delta$, and~$\Lambda$.
\end{prop}

\begin{proof}
In this proof, $C$ denotes a constant that depends only on
$k,e,\kappa_*,c_*,\nu_1,\nu_2,\mu_1,\mu_2,\delta$, and~$\Lambda$. We first collect
the bounds for the coefficients. Since $|A|\le\Lambda$ and
$\nabla\kappa(A)=c_*\kappa(A)\nabla A$, we have
\begin{equation}\label{eq:kappa-bounds}
 \kappa(A)\ge\kappa_0:=\kappa_*\exp(-c_*(1+\Lambda)),\qquad
 \|\kappa(A)\|_{W^{1,\infty}}\le C,\qquad\text{and}\qquad
 \|\kappa(A)\|_{H^k}\le C\bigl(1+\|A\|_{H^k}\bigr),
\end{equation}
where the last bound follows from \eqref{eq:moser}. Since
$\delta\le h\le\Lambda$, the estimate \eqref{eq:moser}, applied to a
smooth function that coincides with $t\mapsto1/t$ on
$\{t\ge\delta\}$, gives $\|h^{-1}\|_{H^k}\le C(1+\|h\|_{H^k})$. As
$\nabla q=h^{-1}\nabla h+c_*\nabla A$, we obtain from
\eqref{eq:prod-tame}
\begin{equation}\label{eq:q-bounds}
 \|\nabla q\|_{L^\infty}\le C\qquad\text{and}\qquad
 \|\nabla q\|_{H^k}
 \le C\bigl(1+\|h\|_{H^k}+\|\nabla h\|_{H^k}
   +\|\nabla A\|_{H^k}\bigr).
\end{equation}
Moreover, $|\Sop n-I|\le2\sqrt2$ by \eqref{eq:d-norm}, since $|n|=1$
and $|I|=\sqrt2$.

Let $|\alpha|\le k$. Applying $\partial^\alpha$ to the first equation
in \eqref{eq:coupled} and taking the $L^2$ inner product with
$\partial^\alpha u$, we get
\begin{equation}\label{eq:cen-id}
\begin{aligned}
 \frac12\ddt\|\partial^\alpha u\|_{L^2}^2
 &=-\langle\partial^\alpha(u\cdot\nabla u),\partial^\alpha u\rangle
  +\bigl\langle\partial^\alpha\bigl(\kappa(A)\Div(\Sop n)\bigr),
    \partial^\alpha u\bigr\rangle\\
 &\quad+\bigl\langle\partial^\alpha\bigl(\kappa(A)(\Sop n-I)\nabla q\bigr),
    \partial^\alpha u\bigr\rangle .
\end{aligned}
\end{equation}
The advective term is estimated in \eqref{eq:en-adv}.

\emph{The stress term.} The Leibniz rule gives
\[
 \partial^\alpha\bigl(\kappa(A)\Div(\Sop n)\bigr)
 =\kappa(A)\,\Div(\Sop\partial^\alpha n)
 +\sum_{0<\beta\le\alpha}\binom\alpha\beta
   \partial^\beta\kappa(A)\,\partial^{\alpha-\beta}\Div(\Sop n) .
\]
For the first term, an integration by parts as in
\eqref{eq:en-stress} gives
\[
 \langle\kappa(A)\,\Div(\Sop\partial^\alpha n),\partial^\alpha u\rangle
 =-\int_{\TT^2}\kappa(A)\,\partial^\alpha n:\partial^\alpha Q\dx
  -\int_{\TT^2}(\Sop\partial^\alpha n)\nabla\kappa(A)
     \cdot\partial^\alpha u\dx ,
\]
where the absolute value of the last integral is at most
$C\|n\|_{H^k}\|u\|_{H^k}$. If $|\alpha|\ge1$, each term of the sum is
a product of a derivative of $\kappa(A)$ of order at least one and a
derivative of $\Sop n$ of order at least one, of total
order~$|\alpha|+1$. By \eqref{eq:prod-interior} (with $|\alpha|+1$ in
place of $j$), \eqref{eq:rn-pointwise}, and \eqref{eq:kappa-bounds},
its $L^2$ norm is bounded by
\[
 C\bigl(\|\nabla\kappa(A)\|_{L^\infty}\|n\|_{H^{|\alpha|}}
  +\|\nabla n\|_{L^\infty}\|\kappa(A)\|_{H^{|\alpha|}}\bigr)
 \le C\bigl(1+\|n\|_{H^k}+\|A\|_{H^k}\bigr).
\]
Summing over $|\alpha|\le k$ and using Lemma~\ref{lem:coercivity-w}
with $\omega=\kappa(A)$, $\omega_0=\kappa_0$, and $\omega_1$ equal to the
constant in the second bound of \eqref{eq:kappa-bounds}, we arrive at
\begin{equation}\label{eq:cen-stress}
 \sum_{|\alpha|\le k}
  \bigl\langle\partial^\alpha\bigl(\kappa(A)\Div(\Sop n)\bigr),
    \partial^\alpha u\bigr\rangle
 \le-\frac{\kappa_0\delta}2\|n\|_{H^k}^2
  +C\bigl(1+\mathcal E_k\bigr)
  +C\,\cD_k^{1/2}\mathcal E_k^{1/2} .
\end{equation}

\emph{The coupling term.} By \eqref{eq:prod-tame},
\eqref{eq:kappa-bounds}, \eqref{eq:q-bounds}, and
\eqref{eq:grad-control},
\[
 \|\kappa(A)(\Sop n-I)\nabla q\|_{H^k}
 \le C\bigl(1+\|A\|_{H^k}+\|n\|_{H^k}+\|h\|_{H^k}
   +\|\nabla h\|_{H^k}+\|\nabla A\|_{H^k}\bigr)
 \le C\bigl(1+\mathcal E_k^{1/2}+\cD_k^{1/2}\bigr),
\]
so that
\begin{equation}\label{eq:cen-coupling}
 \sum_{|\alpha|\le k}
  \bigl\langle\partial^\alpha\bigl(\kappa(A)(\Sop n-I)\nabla q\bigr),
    \partial^\alpha u\bigr\rangle
 \le C\bigl(1+\mathcal E_k\bigr)+C\,\cD_k^{1/2}\mathcal E_k^{1/2} .
\end{equation}
This term contains the derivatives of $h$ and $A$ of order $k+1$,
which are not controlled by $\mathcal E_k$; it corresponds to the term
$(\Sop\bar n-I)\nabla\tilde P$ in the linear analysis above.

\emph{The thickness and the compactness.} Applying $\partial^\alpha$
to the second equation in \eqref{eq:coupled}, taking the $L^2$ inner
product with $\partial^\alpha h$, and integrating by parts, we get
\[
 \frac12\ddt\|\partial^\alpha h\|_{L^2}^2
  +\nu_1\|\nabla\partial^\alpha h\|_{L^2}^2
  +\mu_1\|\Delta_x\partial^\alpha h\|_{L^2}^2
 =\langle\partial^\alpha(hu),\nabla\partial^\alpha h\rangle .
\]
Here we have moved the divergence from $hu$ to $\partial^\alpha h$,
since $\Div\partial^\alpha u$ is controlled neither by $\mathcal E_k$
nor by $\cD_k$ when $|\alpha|=k$. By \eqref{eq:prod-tame}, we have
$\|hu\|_{H^k}\le C(\|u\|_{H^k}+\|h\|_{H^k})$. Summing over
$|\alpha|\le k$, using the Cauchy-Schwarz inequality and
\eqref{eq:grad-control}, and treating the third equation in
\eqref{eq:coupled} in the same way, we obtain
\begin{equation}\label{eq:cen-h}
\begin{aligned}
 &\frac12\ddt\bigl(\|h\|_{H^k}^2+\|A\|_{H^k}^2\bigr)
 +\nu_1\|\nabla h\|_{H^k}^2+\mu_1\|\Delta_xh\|_{H^k}^2
 +\nu_2\|\nabla A\|_{H^k}^2+\mu_2\|\Delta_xA\|_{H^k}^2\\
 &\qquad\le C\mathcal E_k+C\,\cD_k^{1/2}\mathcal E_k^{1/2} .
\end{aligned}
\end{equation}

\emph{Conclusion.} Summing \eqref{eq:cen-id} over $|\alpha|\le k$,
using \eqref{eq:en-adv}, \eqref{eq:cen-stress}, and
\eqref{eq:cen-coupling}, and adding \eqref{eq:cen-h}, we arrive at
\[
 \frac12\ddt\mathcal E_k+c_0\,\cD_k
 \le C\bigl(1+\mathcal E_k\bigr)+C\,\cD_k^{1/2}\mathcal E_k^{1/2},
 \qquad\text{where}\qquad
 c_0=\min\bigl\{\tfrac12\kappa_0\delta,1\bigr\} .
\]
By Young's inequality, the last term is bounded by
$\frac12c_0\,\cD_k+C\mathcal E_k$, and \eqref{eq:energy-coupled}
follows.
\end{proof}

We now complete the proof of the a priori estimate.

\begin{proof}[Proof of Theorem~\ref{thm:coupled}]
We argue as in the proof of Proposition~\ref{prop:galerkin}. Let
$r=r[u]$ and $n=n[u]$, let
\[
 R=2(1+M)\qquad\text{and}\qquad\delta=\tfrac12\min\{d_*,h_*\},
\]
and let $T_2$ be the supremum of all $t\in[0,T_1]$ such that
\begin{equation}\label{eq:c-bootstrap}
 \mathcal E_s(\tau)<R^2,\qquad
 \min_{\TT^2}r(\tau)>\tfrac12d_*,\qquad\text{and}\qquad
 \min_{\TT^2}h(\tau)>\tfrac12h_*
 \qquad\text{for all }\tau\in[0,t].
\end{equation}
By \eqref{eq:coupled-data} and continuity, $T_2>0$. In the rest of the
proof, $C_1$, $C_2$, and $C_3$ denote constants that depend only on
the quantities listed in the theorem. By the Sobolev embedding,
\eqref{eq:hyp-coupled} holds on $[0,T_2)$ with this $\delta$ and with
$\Lambda=C_{\mathrm S}R$, where $C_{\mathrm S}$ depends only on~$s$.
Hence, Proposition~\ref{prop:energy-coupled} with $k=s$ gives
\begin{equation}\label{eq:c-Es}
 \ddt\mathcal E_s+c_0\,\cD_s
 \le C_1\bigl(1+\mathcal E_s\bigr)\le C_1(1+R^2)
 \qquad\text{on }[0,T_2),
\end{equation}
where $c_0>0$ also depends only on the quantities listed in the
theorem. Next, we bound the time derivatives. On $[0,T_2)$, the
norms $\|\kappa(A)\|_{H^{s-1}}$, $\|\nabla q\|_{H^{s-1}}$, and
$\|n\|_{H^{s-1}}$ are bounded by constants of this type, by
\eqref{eq:kappa-bounds} and \eqref{eq:q-bounds} with $k=s-1$ and by
\eqref{eq:rn-sobolev}. By \eqref{eq:coupled}, the algebra property of
$H^{s-1}$, and the inequality
$\|\Delta_x^2f\|_{H^{s-2}}\le2\|\Delta_xf\|_{H^s}$, we therefore have
\begin{equation}\label{eq:c-dt}
 \|\partial_tu\|_{H^{s-1}}+\|\partial_th\|_{H^{s-2}}
 \le C_2\bigl(1+\cD_s^{1/2}\bigr)
 \qquad\text{on }[0,T_2).
\end{equation}
Moreover, by \eqref{eq:d-lip} and the Sobolev embedding (recall that
$s-2\ge2$), for $t\in[0,T_2)$,
\begin{equation}\label{eq:c-r}
 \|r(t)-r(0)\|_{L^\infty}\le C_3\|u(t)-u(0)\|_{H^{s-1}}
 \quad\text{and}\quad
 \|h(t)-h(0)\|_{L^\infty}\le C_3\|h(t)-h(0)\|_{H^{s-2}} .
\end{equation}

We now fix $T>0$, depending only on the quantities listed in the
theorem, such that
\begin{equation}\label{eq:c-T}
 C_1(1+R^2)\,T\le1\qquad\text{and}\qquad
 C_2C_3\Bigl(T+\Bigl(\frac{(M^2+1)\,T}{c_0}\Bigr)^{1/2}\Bigr)
 \le\tfrac14\min\{d_*,h_*\},
\end{equation}
and we let $0\le t<\min\{T_2,T\}$. Integrating \eqref{eq:c-Es} in time
and using \eqref{eq:coupled-data} and the first condition in
\eqref{eq:c-T}, we obtain
\begin{equation}\label{eq:c-improved}
 \mathcal E_s(t)\le M^2+1\le\tfrac14R^2\qquad\text{and}\qquad
 c_0\int_0^t\cD_s\dtau\le M^2+1 .
\end{equation}
Integrating \eqref{eq:c-dt} in time and using the Cauchy-Schwarz
inequality and \eqref{eq:c-improved}, we get
\[
 \|u(t)-u(0)\|_{H^{s-1}}+\|h(t)-h(0)\|_{H^{s-2}}
 \le C_2\Bigl(t+\Bigl(\frac{(M^2+1)\,t}{c_0}\Bigr)^{1/2}\Bigr),
\]
so that, by \eqref{eq:c-r}, the second condition in \eqref{eq:c-T},
and \eqref{eq:coupled-data},
\begin{equation}\label{eq:c-improved-2}
 \min_{\TT^2}r(t)\ge\tfrac34d_*\qquad\text{and}\qquad
 \min_{\TT^2}h(t)\ge\tfrac34h_* .
\end{equation}
It follows that $T_2\ge T_0=\min\{T,T_1\}$. Indeed, if $T_2<T_0$, then
by continuity the bounds \eqref{eq:c-improved} and
\eqref{eq:c-improved-2} hold at $t=T_2$, so that
\eqref{eq:c-bootstrap} holds on a slightly larger interval, in
contradiction with the definition of~$T_2$. Therefore,
\eqref{eq:c-improved} and \eqref{eq:c-improved-2} hold on $[0,T_0)$
and, by continuity, on $[0,T_0]$. Together with
\eqref{eq:grad-control} for $k=s$, this proves the theorem.
\end{proof}

\vspace{0.5cm}

{\bf{Acknowledgments.}} I.K.~was supported in part by the Simons grant SFI-MPS-TSM-00025796.
Q.L.~was supported in part by the Simons grant SFI-MPS-TSM-00013384.

\vspace{0.5cm}

{\bf{Data Availability Statement.}} The research does not have any associated data.

\vspace{0.5cm}

{\bf{Conflict of Interest.}} The authors declare that there is no conflict of interest.

\vspace{0.5cm}

{\bf{AI Acknowledgment.}}
The authors formulated the problem, namely, the analysis of Hibler's original stress, without regularization, for initial data whose strain rate vanishes nowhere, and directed the research throughout, including the extension to the coupled system with Hibler's original diffusion terms. Under the authors' direction, the generative artificial intelligence tool Claude Fable 5.2 (Anthropic) was used in deriving estimates and proofs and in preparing the text. The authors have verified all arguments and take full responsibility for the manuscript.

\end{document}